\documentclass[12pt]{article}%
\usepackage{amsmath, amsthm, amssymb, bm}
\usepackage{amsfonts}
\usepackage{mathtools}
\usepackage{mathbbol}
\usepackage{latexsym}
\usepackage{stmaryrd}
\usepackage{mathabx} 
\usepackage{comment}
\usepackage{graphicx} 
\usepackage[inline]{enumitem}
\usepackage{tikz}
\usepackage{tikz-cd}
\usepackage{multicol}
\usepackage{mathdots}
\usepackage{rotating}
\usepackage{xparse} 
\usepackage{mdframed}
\usepackage{mathtools}

\usepackage{hyperref}
\hypersetup{
    colorlinks=true,
    linkcolor=blue,
    citecolor=blue,
    filecolor=pink,
    urlcolor=pink,
}

\theoremstyle{definition}
\newtheorem{theorem}{Theorem}
\newtheorem{corollary}[theorem]{Corollary}
\newtheorem{proposition}[theorem]{Proposition}

\newtheorem{lemma}[theorem]{Lemma}
\newtheorem{remark}[theorem]{Remark}
\newtheorem{definition}[theorem]{Definition}
\newtheorem{introthm}{Theorem}

\numberwithin{theorem}{section}
\numberwithin{equation}{section}

\newcommand{\Coh}{\mathrm{Coh}}
\newcommand{\Qcoh}{\mathrm{Qcoh}}
\newcommand{\im}{\mathrm{im}}
\newcommand{\An}{\mathsf{An}}
\newcommand{\hotimes}{\mathbin{\hat\otimes}}
\newcommand{\quot}{/\!\!/}
\newcommand{\Spec}{\operatorname{Spec}}
\newcommand{\id}{\operatorname{id}}

\title{Analytic Good Moduli Spaces}
\author{Yung-Chen Li}

\begin{document}

\date{}
\maketitle

\begin{abstract}
We introduce analytic good moduli spaces and prove that they are stable under arbitrary base change. For quotient stacks, we identify them with analytic Hilbert quotients. Let $\mathcal{X}$ be an algebraic stack of finite type over $\mathbb{C}$ with affine diagonal and let $Y$ be a separated algebraic space of finite type over $\mathbb{C}$. We prove a GAGA-type theorem: a morphism $\pi\colon\mathcal{X}\to Y$ is a good moduli space if and only if its analytification is an analytic good moduli space. As a key ingredient in the proof, we establish an analytic version of Luna's fundamental lemma.
\end{abstract}

\section{Introduction}

\subsection*{Moduli spaces and stacks}

A moduli problem asks for a space whose points are the isomorphism classes of a given kind of geometric object. In algebraic geometry, one encodes such a problem in a \emph{moduli functor} $\mathcal{M}\colon\mathsf{Sch}^{op}\to\mathsf{Set}$ sending a scheme $T$ to the set of isomorphism classes of families of objects parametrized by $T$. If $\mathcal{M}$ is representable by a scheme $M$, then $M$ is called a \emph{fine moduli space}; it carries a universal family, of which every family is a pullback. For example, the Hilbert scheme $\mathrm{Hilb}^P(X)$ is a fine moduli space for closed subschemes of a projective scheme $X$ with Hilbert polynomial $P$.

Moduli functors are rarely representable, and the obstruction is the presence of automorphisms. An object with a non-trivial automorphism can be used to glue a family which is locally trivial but not globally trivial; such a family and the trivial family induce the same map to any candidate moduli space. Moreover, objects with positive-dimensional automorphism groups often occur as special fibers of families over $\mathbb{A}^1$ whose fibers over $\mathbb{A}^1\setminus\{0\}$ are all isomorphic to a fixed object $p$, while the fiber over $0$ is a different object $q$. In any moduli space the point corresponding to $p$ then has $q$ in its closure, so it is not a closed point.

There are two classical ways to proceed. The first is to give up the universal family and ask only for a \emph{coarse moduli space}: a scheme $M$ with a natural transformation $\psi\colon\mathcal{M}\to\mathrm{Hom}(-,M)$ which is bijective on $k$-points for every algebraically closed field $k$ and through which every natural transformation $\mathcal{M}\to\mathrm{Hom}(-,N)$ to a scheme $N$ factors uniquely. Coarse moduli spaces are typically constructed by first rigidifying the objects and then taking a quotient. For instance, a smooth curve $C$ of genus $g\geq 2$ together with a basis of $H^0(C,\omega_C^{\otimes 3})$ is the same as a tricanonically embedded curve in $\mathbb{P}^{5g-6}$; these are parametrized by a locally closed subscheme $H$ of a Hilbert scheme of $\mathbb{P}^{5g-6}$, on which $\mathrm{PGL}_{5g-5}$ acts by change of basis, and Mumford constructed the coarse moduli space of curves as the quotient of $H$ by this action using \emph{geometric invariant theory} (GIT) \cite{GIT}. In general, GIT produces a quotient of the semistable locus of a quasi-projective scheme with a linearized action of a reductive group.

The second way is to keep the automorphisms and replace the functor by a \emph{stack} $\mathcal{M}$, which assigns to each scheme $T$ the groupoid of families over $T$ and their isomorphisms, subject to some gluing conditions. A stack is \emph{algebraic} if its diagonal is representable and it admits a smooth surjection from a scheme, and it is a \emph{Deligne--Mumford stack} \cite{DM} if moreover the automorphism groups of its points are finite and reduced. One still wants an honest space approximating $\mathcal{M}$. A \emph{coarse moduli space} of $\mathcal{M}$ is a morphism $\pi\colon\mathcal{M}\to M$ to an algebraic space which is bijective on geometric points and universal for morphisms to algebraic spaces; by the Keel--Mori theorem \cite{KM} it exists whenever $\mathcal{M}$ has finite inertia, for example for separated Deligne--Mumford stacks. When automorphism groups have positive dimension this is too much to ask, and Alper \cite{Alper} introduced the notion of a \emph{good moduli space} $\pi\colon\mathcal{X}\to Y$, modelled on the morphism $[\Spec A/G]\to\Spec A^G$ for a reductive group $G$ acting on an affine scheme $\Spec A$. By the local structure theorem of Alper, Hall and Rydh \cite{AHR}, every good moduli space is of this form \'etale locally on $Y$, under mild hypotheses.

\subsection*{Analytic good moduli spaces}

In complex analytic geometry, the counterpart of the affine GIT quotient is the \emph{analytic Hilbert quotient} $X\to X\quot G$ of a Stein space $X$ by a complex reductive group $G$, due to Snow \cite{Snow} and Heinzner \cite{Heinzner91}. The purpose of this paper is to define and study the corresponding notion for analytic stacks. In the analytic category, quasi-coherent sheaves are not well-behaved, so Alper's definition does not carry over directly. Instead we take the conclusion of the local structure theorem as the definition: a morphism $\pi\colon\mathcal{X}\to Y$ from an analytic stack to an analytic space is an \emph{analytic good moduli space} if $Y$ is covered by Stein open subsets $U$ over which $\pi$ is isomorphic to $[X/G]\to X\quot G$ for a Stein space $X$ with an action of a complex reductive group $G$ (Definition \ref{def:agms}). The group $G$ is allowed to vary with $U$.

Our first result says that for a global quotient stack this notion recovers the analytic Hilbert quotient, even though the definition allows local presentations by other groups.

\begin{introthm}[=Theorem \ref{thm:agmsiffhilbert}]\label{thmA}
    Let $G$ be a complex reductive group acting holomorphically on an analytic space $X$, and let $\phi\colon X\to Y$ be a $G$-invariant holomorphic map with induced morphism $\pi\colon[X/G]\to Y$. Then $\pi$ is an analytic good moduli space if and only if $\phi$ is an analytic Hilbert quotient.
\end{introthm}

We then show that analytic good moduli spaces have the properties one expects from the algebraic theory. If $\pi\colon\mathcal{X}\to Y$ is an analytic good moduli space, then $\mathcal{O}_Y\to\pi_*\mathcal{O}_{\mathcal{X}}$ is an isomorphism and $\pi_*$ is exact and preserves coherence (Proposition \ref{prop:exact}), which is the analogue of Alper's definition for coherent sheaves. The notion is stable under arbitrary base change $Y'\to Y$ (Proposition \ref{prop:basechange}). Moreover $\pi$ is surjective, maps closed substacks onto closed analytic subspaces, separates disjoint closed substacks, identifies the points of $Y$ with the closed points of $\mathcal{X}$, and is universal for morphisms from $\mathcal{X}$ to analytic spaces (Proposition \ref{prop:main}); in particular an analytic good moduli space is unique if it exists.

\subsection*{Comparison with the algebraic theory}

A scheme $X$ locally of finite type over $\mathbb{C}$ has an associated analytic space $X^{an}$, and many properties of schemes and their morphisms can be checked after analytification. The same construction applies to algebraic stacks. It is therefore natural to ask whether a morphism $\pi\colon\mathcal{X}\to Y$ is a good moduli space if and only if $\pi^{an}\colon\mathcal{X}^{an}\to Y^{an}$ is an analytic good moduli space. Our second main result answers this affirmatively.

\begin{introthm}[=Theorem \ref{thm:gmsiffagms}]\label{thmB}
    Let $\mathcal{X}$ be an algebraic stack of finite type over $\mathbb{C}$ with affine diagonal, let $Y$ be a separated algebraic space of finite type over $\mathbb{C}$, and let $\pi\colon\mathcal{X}\to Y$ be a morphism with analytification $\pi^{an}\colon\mathcal{X}^{an}\to Y^{an}$. Then $\pi$ is a good moduli space if and only if $\pi^{an}$ is an analytic good moduli space.
\end{introthm}

Combined with Theorem \ref{thmA}, this gives a criterion for group actions: for a reductive group $G$ acting on a separated scheme $X$ of finite type over $\mathbb{C}$, a $G$-invariant morphism $X\to Y$ is a good quotient if and only if $X^{an}\to Y^{an}$ is an analytic Hilbert quotient (Corollary \ref{cor:affGITiffHilb}). The implication from analytic Hilbert quotients to good quotients is closely related to Greb's work on the algebraicity of compact analytic Hilbert quotients \cite{Greb15} (see also \cite{Greb10}). In particular, our results provide an affineness criterion for quotient morphisms without any properness assumption on the target. For a detailed comparison, see Remark \ref{rem:GITiffHilb}.

The implication from $\pi$ to $\pi^{an}$ follows from the local structure theorem \cite{AHR} and the fact that the analytification of an affine GIT quotient is an analytic Hilbert quotient. The converse is the main point. Given a closed point $x$ of $\mathcal{X}$, we first show that its stabilizer is reductive, so that \cite{AHR} provides an \'etale chart $[\Spec A/G_x]\to\mathcal{X}$. We must show that this chart is, near $x$, the base change of an \'etale map $\Spec A^{G_x}\to Y$. Algebraically this is the role of Luna's fundamental lemma (cf. \cite{LunaSlice}, see also \cite[Proposition 4.13]{AHR}): if a reductive group $G$ acts on affine varieties $X$ and $Y$, and $\varphi\colon X\to Y$ is a $G$-equivariant morphism which is \'etale at a point $x$ such that the orbits $Gx$ and $G\varphi(x)$ are closed and $\varphi|_{Gx}$ is injective, then there are saturated open neighborhoods $U\ni x$ and $V\ni\varphi(x)$ such that $U\quot G\to V\quot G$ is \'etale and $U\simeq(U\quot G)\times_{V\quot G}V$.
In our situation, however, the target is only known to be an analytic Hilbert quotient, so we need an analytic version.

\begin{introthm}[=Theorem \ref{thm:AnLunafundlem}]\label{thmC}
    Let $p_X\colon X\to X\quot G$ and $p_Y\colon Y\to Y\quot G$ be analytic Hilbert quotients, let $f\colon X\to Y$ be a $G$-equivariant \'etale holomorphic map, and let $g\colon X\quot G\to Y\quot G$ be the induced map. Let $x\in X$ and $y=f(x)$. If
    \begin{enumerate}[label=(\roman*)]
        \item $Gy\subset Y$ is a closed $G$-orbit, and
        \item $f|_{Gx}$ is injective,
    \end{enumerate}
    then $Gx\subset X$ is a closed $G$-orbit, and there are open neighborhoods $N$ of $p_X(x)$ and $W$ of $p_Y(y)$ such that $f$ restricts to a biholomorphic map $p_X^{-1}(N)\xrightarrow{\sim}p_Y^{-1}(W)$ and $g$ restricts to a biholomorphic map $N\xrightarrow{\sim}W$. In particular, $g$ is \'etale at $p_X(x)$ and $p_X^{-1}(N)\simeq N\times_W p_Y^{-1}(W)$.
\end{introthm}

Analytic versions of Luna’s fundamental lemma have previously been studied by Heinzner \cite[\S2 Proposition 2]{Heinzner88} and Heinzner–Schwarz \cite[Lemma 14.3]{HS}. A closely related local biholomorphism between saturated open neighborhoods also appears in the proof of \cite[Proposition 3.11]{Greb15}. Here we formulate the result in terms of analytic Hilbert quotients, allowing possibly nonreduced analytic spaces, and give a direct proof adapted to our setting. In particular, the closedness of $Gx$ follows from our assumptions. Let $K\subset G$ be a maximal compact subgroup. Since $f$ is a local biholomorphism which is injective on the compact set $Kx$, it has a $K$-equivariant holomorphic inverse on a neighborhood of $Ky$. By results of Heinzner \cite{Heinzner91} on orbit-convexity, this neighborhood can be chosen so that $K$-equivariant holomorphic maps on it extend uniquely to $G$-equivariant holomorphic maps on a saturated open neighborhood of $Gy$; the extension of the local inverse is a section of $f$, and its image is the desired saturated neighborhood of $Gx$.

Theorem \ref{thmC} shows that the chart $[\Spec A/G_x]\to\mathcal{X}$ is the base change of $\Spec A^{G_x}\to Y$ over a Euclidean neighborhood of the image of $x$. To finish the proof of Theorem \ref{thmB} we show that the locus where this fails is constructible, so that it also holds over a Zariski open neighborhood, and then conclude by \'etale descent for good moduli spaces \cite{Alper}.

\subsection*{Organization}

In Section \ref{sec:hilbert} we recall the facts on Stein spaces, analytic Hilbert quotients and coherent $G$-sheaves that we need, and in Section \ref{sec:stacks} we recall analytic stacks and quotient stacks. In Section \ref{sec:agms} we define analytic good moduli spaces (Definition \ref{def:agms}), prove Theorem \ref{thmA} and establish their basic properties. In Section \ref{sec:analytification} we recall the analytification of algebraic stacks and prove Theorem \ref{thmC} and Theorem \ref{thmB}.

\subsection*{Conventions}

Throughout, an \emph{analytic space} means a complex analytic space in the sense of \cite{GR}: it is not necessarily reduced, and it is assumed to be Hausdorff with countable topology. Morphisms of analytic spaces are called \emph{holomorphic maps}. For an analytic space $X$ we write $\mathcal{O}(X)=\mathcal{O}_X(X)$. Unless stated otherwise, $G$ denotes a complex reductive group (defined as the complexification of a compact Lie group), and a \emph{$G$-space} is an analytic space equipped with a holomorphic $G$-action.

\subsection*{Acknowledgements}

The author would like to thank his advisor, Yuji Odaka, for his constant support and for carefully reading the drafts of this paper. The author is also grateful to Eiji Inoue for many fruitful discussions concerning his construction of K-moduli of Fano manifolds admitting K\"ahler--Ricci solitons. Those discussions greatly contributed to the development of the theory of analytic good moduli spaces introduced in this paper.

\subsection*{AI Disclosure}

Anthropic's Claude Fable 5.2 and OpenAI's ChatGPT Astra-6.3  were used in the preparation of this paper to correct typographical errors, improve the exposition, check mathematical details, and identify relevant references. In particular, Claude suggested the use of Theorem \ref{thm:closure} in the proof of Lemma \ref{lem:tensor}, pointed the author to the related result in \cite{Cartan}, and suggested a reference for Proposition \ref{prop:tensor}. Apart from these contributions, the author developed the mathematical arguments independently.

After completing a draft of the manuscript, the author asked ChatGPT to review it. ChatGPT drew the author's attention to earlier results closely related to Theorem \ref{thmC} and Corollary \ref{cor:affGITiffHilb}. The author had already proved both results before becoming aware of these works. For a detailed comparison, see the discussions following Theorem \ref{thmB} and \ref{thmC} in the introduction, the beginning of Section \ref{subsec:AnLunafundlem}, and Remark \ref{rem:GITiffHilb}.

The author has verified all AI-assisted revisions incorporated into the manuscript and takes full responsibility for the entire content of this paper.

\section{Stein Spaces and Analytic Hilbert Quotients}\label{sec:hilbert}

\subsection{Stein spaces}

We recall some facts about Stein spaces that will be used later.

\begin{lemma}\label{lem:steinbasic}
    Let $f\colon X\to Y$ be a holomorphic map with $X$ Stein, and let $V\subset Y$ be a Stein open subset. Then $f^{-1}(V)$ is Stein.
\end{lemma}

\begin{proof}
    The graph embedding $(\mathrm{id},f)\colon f^{-1}(V)\to X\times V$ is a closed embedding.
\end{proof}

The following theorem was proved by Cartan \cite{Cartan} for domains of holomorphy in $\mathbb{C}^n$. The same argument works in general. We give a sketch of the proof here for the reader's convenience.

\begin{theorem}\label{thm:closure}
    Let $X$ be a Stein space, $\mathcal{F}$ a coherent sheaf on $X$ and $M\subset\mathcal{F}(X)$ an $\mathcal{O}(X)$-submodule. If $M$ is closed and generates $\mathcal{F}_x$ for every $x\in X$, then $M=\mathcal{F}(X)$.
\end{theorem}

\begin{proof}
    Let $s\in\mathcal{F}(X)$. Choose a relatively compact Runge exhaustion $\{W_i\}$ of $X$. Since $W_i$ is relatively compact, there are finitely many $m_1,\,\dots,\,m_p\in M$ that generate $\mathcal{F}|_{W_i}$. We get a surjection $\mathcal{O}_{W_i}^p\to\mathcal{F}|_{W_i}$. By Cartan's Theorem B, $s$ can be written as $s|_{W_i}=\sum_{j=1}^p a_jm_j$ where $a_j\in\mathcal{O}(W_i)$. Since $W_i$ is Runge, choose $b_j\in\mathcal{O}(X)$ such that $\sum b_jm_j\in M$ approximate $s$ in $W_i$. Then the standard diagonal argument gives $s\in\overline{M}=M$.
\end{proof}

\begin{theorem}[{\cite{Forster, Benoist}}]\label{thm:benoist}
    There is an anti-equivalence of categories between Stein spaces with holomorphic maps and Stein algebras with $\mathbb{C}$-algebra morphisms.
\end{theorem}

The theorem was proved by Forster \cite{Forster} if the morphisms in the category of Stein algebras are assumed to be continuous, and generalized by Benoist \cite{Benoist}.

We write $\hotimes$ for the complete (projective) tensor product of Fr\'echet spaces. The spaces $\mathcal{O}(X)$ are nuclear, so there is no ambiguity in the choice of the tensor product topology \cite{Treves}.

\begin{proposition}[\cite{Kaup}]\label{prop:tensor}
    Let $X$ and $Y$ be Stein spaces. Then the map $f\otimes g\mapsto\mathrm{pr}_1^*f\cdot\mathrm{pr}_2^*g$ induces an isomorphism of Fr\'echet algebras $\mathcal{O}(X)\hotimes\mathcal{O}(Y)\simeq\mathcal{O}(X\times Y)$.
\end{proposition}

\begin{definition}\label{def:relativetensor}
    Let $S$ be a Stein space and let $E$, $F$ be Fr\'echet spaces with continuous $\mathcal{O}(S)$-module structures. We define
    \[E\hotimes_{\mathcal{O}(S)}F\coloneqq(E\hotimes F)\,\big/\,\overline{\operatorname{span}}\{se\otimes f-e\otimes sf\mid e\in E,\ f\in F,\ s\in\mathcal{O}(S)\}.\]
\end{definition}

\subsection{Analytic Hilbert quotients}

We recall the notion of analytic Hilbert quotients, the analytic analogue of GIT quotients \cite{GIT}. We refer to \cite{Snow, Heinzner91, HMP, HH} for details.

\begin{definition}\label{def:locallystein}
    A holomorphic map $\pi\colon X\to Y$ is \textbf{locally Stein} if every point of $Y$ has a Stein open neighborhood $V$ such that $\pi^{-1}(V)$ is Stein.
\end{definition}

\begin{definition}\label{def:hilbertquotient}
    Let $X$ be a $G$-space. A $G$-invariant holomorphic map $\pi\colon X\to Y$ to an analytic space $Y$ is called an \textbf{analytic Hilbert quotient} if
    \begin{enumerate}[label=(\roman*)]
        \item $\pi$ is locally Stein;
        \item the natural map $\mathcal{O}_Y\to(\pi_*\mathcal{O}_X)^G$ is an isomorphism, where $(\pi_*\mathcal{O}_X)^G(V)=\mathcal{O}(\pi^{-1}(V))^G$ for $V\subset Y$ open.
    \end{enumerate}
\end{definition}

The existence of an analytic Hilbert quotient is known for Stein $G$-spaces. It was proved in \cite{Snow, Heinzner91} for reduced Stein spaces; the extension to non-reduced Stein spaces is due to \cite{HH}.

\begin{theorem}[{\cite{Snow, Heinzner91, HH}}]\label{thm:steinquotient}
    Let $X$ be a Stein $G$-space. Then there exist a Stein space $X\quot G$ and a surjective $G$-invariant holomorphic map $q\colon X\to X\quot G$ such that
    \begin{enumerate}[label=(\roman*)]
        \item $\mathcal{O}_{X\quot G}\to(q_*\mathcal{O}_X)^G$ is an isomorphism;
        \item every $G$-invariant holomorphic map from $X$ to an analytic space factors uniquely through $q$;
        \item every fiber of $q$ contains exactly one closed $G$-orbit.
    \end{enumerate}
\end{theorem}

We give some basic properties of analytic Hilbert quotients.

\begin{proposition}\label{prop:hilbertproperties}
    Let $X$ be a $G$-space and $\pi\colon X\to Y$ an analytic Hilbert quotient.
    \begin{enumerate}[label=(\roman*)]
        \item For every open subset $V\subset Y$, the restriction $\pi^{-1}(V)\to V$ is an analytic Hilbert quotient.
        \item $\pi$ is surjective, and every fiber of $\pi$ contains exactly one closed $G$-orbit.
        \item If $A_1,\,A_2$ are closed $G$-invariant subspaces of $X$, then $\pi(A_1\cap A_2)=\pi(A_1)\cap\pi(A_2)$.
        \item $\pi$ is a categorical quotient: every $G$-invariant holomorphic map from $X$ to an analytic space $Z$ factors uniquely through $\pi$. In particular, an analytic Hilbert quotient of $X$ is unique up to unique isomorphism.
        \item If $X$ is Stein, then $Y\simeq X\quot G$; in particular $Y$ is Stein.
        \item If $Y$ is Stein, then $X$ is Stein.
    \end{enumerate}
\end{proposition}

\begin{proof}
    Let $V\subset Y$ be a Stein open subset such that $X_V\coloneqq\pi^{-1}(V)$ is Stein. By Lemma~\ref{lem:steinbasic}, every Stein open subset of $V$ has the same property, so such subsets form a basis of the topology of $Y$. Let $q\colon X_V\to Q\coloneqq X_V\quot G$ be the quotient of Theorem~\ref{thm:steinquotient}. By Theorem~\ref{thm:steinquotient}(ii), $\pi|_{X_V}$ factors uniquely as $h\circ q$ with $h\colon Q\to V$. The maps $\mathcal{O}(V)\to\mathcal{O}(X_V)^G$ and $\mathcal{O}(Q)\to\mathcal{O}(X_V)^G$ are continuous bijections of Fr\'echet spaces, hence topological isomorphisms by the open mapping theorem. Therefore $h^*\colon\mathcal{O}(V)\to\mathcal{O}(Q)$ is an isomorphism of topological algebras, and $h$ is an isomorphism by Theorem~\ref{thm:benoist}. Thus, over each such $V$, $\pi$ is isomorphic to the quotient of Theorem~\ref{thm:steinquotient}.
    \begin{enumerate}[label=(\roman*)]
        \item Condition (ii) of Definition~\ref{def:hilbertquotient} restricts to $V$, and condition (i) holds because the subsets above form a basis of the topology.
        \item follows from Theorem~\ref{thm:steinquotient}, since the fibers of $\pi$ are closed.
        \item See \cite{HMP, HH}.
        \item Let $\varphi\colon X\to Z$ be $G$-invariant. Over each $V$ as above, $\varphi|_{\pi^{-1}(V)}$ factors uniquely through $\pi^{-1}(V)\to V$ by Theorem~\ref{thm:steinquotient}(ii). Since these $V$ form a basis of the topology, the local factorizations agree on overlaps and glue to a unique $f\colon Y\to Z$ with $\varphi=f\circ\pi$.
        \item By (iv) and Theorem~\ref{thm:steinquotient}, both $Y$ and $X\quot G$ are categorical quotients of $X$.
        \item See \cite{HMP, HH}.
    \end{enumerate}
\end{proof}

We give an important class of analytic Hilbert quotients that will be used repeatedly. By a \emph{principal $G$-bundle} over an analytic space $T$ we mean a $G$-space $P$ with a $G$-invariant holomorphic map $P\to T$ which is, locally on $T$, $G$-equivariantly isomorphic to the trivial bundle $T\times G\to T$.

\begin{lemma}\label{lem:principal}
    Let $\rho\colon P\to T$ be a principal $G$-bundle. Then $\rho$ is an analytic Hilbert quotient. In particular, every $G$-invariant holomorphic map from $P$ to an analytic space descends uniquely to $T$, and $P$ is Stein if and only if $T$ is Stein.
\end{lemma}

\begin{proof}
    Locally on $T$, $\rho$ is the projection $V\times G\to V$ with $V$ Stein; then $V\times G$ is Stein and $\mathcal{O}(V'\times G)^G=\mathcal{O}(V')$ for every open $V'\subset V$. The remaining assertions follow from Proposition~\ref{prop:hilbertproperties}(iv), (v) and (vi).
\end{proof}

\subsection{Coherent \texorpdfstring{$G$}{G}-sheaves}

Let $X$ be a $G$-space with action $\sigma\colon G\times X\to X$ and projection $\mathrm{pr}_2\colon G\times X\to X$.

\begin{definition}\label{def:Gsheaf}
    A \textbf{coherent $G$-sheaf} on $X$ is a coherent sheaf $\mathcal{F}$ on $X$ together with an isomorphism $\alpha\colon\mathrm{pr}_2^*\mathcal{F}\to\sigma^*\mathcal{F}$ on $G\times X$ satisfying the usual cocycle condition on $G\times G\times X$. Morphisms of coherent $G$-sheaves are morphisms of sheaves compatible with $\alpha$. We denote the resulting category by $\Coh^G(X)$.
\end{definition}

This is an abelian category. For a $G$-invariant open subset $U\subset X$, restricting $\alpha$ to $\{g\}\times U$ defines a linear action of $G$ on $\mathcal{F}(U)$, and we put
\[\mathcal{F}(U)^G\coloneqq\{s\in\mathcal{F}(U)\mid\alpha(\mathrm{pr}_2^*s)=\sigma^*s\}.\]
This is the space of invariants of the $G$-action on $\mathcal{F}(U)$. For a $G$-invariant holomorphic map $\pi\colon X\to Y$ we denote by $(\pi_*\mathcal{F})^G$ the sheaf of $\mathcal{O}_Y$-modules $V\mapsto\mathcal{F}(\pi^{-1}(V))^G$.

\begin{theorem}[{\cite{HH, Roberts}}]\label{thm:coherence}
    Let $X$ be a $G$-space, $\pi\colon X\to Y$ an analytic Hilbert quotient and $\mathcal{F}$ a coherent $G$-sheaf on $X$.
    \begin{enumerate}[label=(\roman*)]
        \item For every $G$-invariant open subset $U\subset X$, the representation of a maximal compact subgroup $K\subset G$ on the Fr\'echet space $\mathcal{F}(U)$ is continuous, and $\mathcal{F}(U)^K=\mathcal{F}(U)^G$.
        \item $(\pi_*\mathcal{F})^G$ is a coherent $\mathcal{O}_Y$-module.
    \end{enumerate}
\end{theorem}

\begin{proposition}\label{prop:invariantsexact}
    Let $\pi\colon X\to Y$ be an analytic Hilbert quotient. Then the functor
    \[\Coh^G(X)\to\Coh(Y),\qquad\mathcal{F}\mapsto(\pi_*\mathcal{F})^G\]
    is exact.
\end{proposition}

\begin{proof}
    Let $0\to\mathcal{F}'\to\mathcal{F}\to\mathcal{F}''\to0$ be an exact sequence in $\Coh^G(X)$. Let $V\subset Y$ be a Stein open subset such that $U=\pi^{-1}(V)$ is Stein. By Cartan's Theorem B,
    \[0\to\mathcal{F}'(U)\to\mathcal{F}(U)\to\mathcal{F}''(U)\to0\]
    is exact, and the maps are continuous and $G$-equivariant. Taking invariants is left exact. If $s''\in\mathcal{F}''(U)^G$ and $s\in\mathcal{F}(U)$ is a lift, then by Theorem~\ref{thm:coherence}(i) the average $\int_K k\cdot s\,dk$ lies in $\mathcal{F}(U)^K=\mathcal{F}(U)^G$, and maps to $\int_K k\cdot s''\,dk=s''$. Hence
    \[0\to\mathcal{F}'(U)^G\to\mathcal{F}(U)^G\to\mathcal{F}''(U)^G\to0\]
    is exact. Since such $V$ form a basis of the topology of $Y$ by Lemma~\ref{lem:steinbasic}, the sequence $0\to(\pi_*\mathcal{F}')^G\to(\pi_*\mathcal{F})^G\to(\pi_*\mathcal{F}'')^G\to0$ is exact.
\end{proof}

\section{Analytic Stacks}\label{sec:stacks}

Let $\An$ be the category of analytic spaces, equipped with the Grothendieck topology generated by open coverings. By a \emph{stack} we mean a stack in groupoids over $\An$. We identify an analytic space $T$ with the stack it represents; by the $2$-Yoneda lemma, objects of $\mathcal{X}(T)$ are the same as morphisms $T\to\mathcal{X}$. Fiber products of stacks are always $2$-fiber products.

\begin{definition}
    A morphism of stacks $\mathcal{X}\to\mathcal{Y}$ is \textbf{representable} if for every morphism $T\to\mathcal{Y}$ from an analytic space, the base change $\mathcal{X}\times_{\mathcal{Y}}T$ is an analytic space.
\end{definition}

Let $\mathbf{P}$ be a property of holomorphic maps which is stable under base change and local on the target, such as being smooth, surjective, an open embedding, a closed embedding or a principal $G$-bundle. A representable morphism $\mathcal{X}\to\mathcal{Y}$ is said to have property $\mathbf{P}$ if for every morphism $T\to\mathcal{Y}$ from an analytic space, the holomorphic map $\mathcal{X}\times_{\mathcal{Y}}T\to T$ has property $\mathbf{P}$.

\begin{definition}\label{def:anstack}
    A stack $\mathcal{X}$ is an \textbf{analytic stack} if the diagonal $\mathcal{X}\to\mathcal{X}\times\mathcal{X}$ is representable and there exists a smooth surjective morphism $u\colon U\to\mathcal{X}$ from an analytic space $U$. Such a morphism is called an \textbf{atlas}.
\end{definition}

Representability of the diagonal implies that every morphism $T\to\mathcal{X}$ from an analytic space is representable, so the conditions on $u$ make sense.

\begin{definition}
    Let $\mathcal{X}$ be an analytic stack.
    \begin{enumerate}[label=(\roman*)]
        \item An \textbf{open} (resp.\ \textbf{closed}) \textbf{substack} of $\mathcal{X}$ is a representable open (resp.\ closed) embedding $\mathcal{Z}\to\mathcal{X}$.
        \item The set $|\mathcal{X}|$ of \textbf{points} of $\mathcal{X}$ is the set of isomorphism classes of objects of $\mathcal{X}(\mathrm{pt})$. It is equipped with the topology whose open subsets are the $|\mathcal{U}|$ for open substacks $\mathcal{U}\subset\mathcal{X}$. A point is \textbf{closed} if it is closed in this topology.
    \end{enumerate}
\end{definition}

If $u\colon U\to\mathcal{X}$ is an atlas, then $|U|\to|\mathcal{X}|$ is a continuous open surjection, so $|\mathcal{X}|$ carries the quotient topology. For a morphism $\pi\colon\mathcal{X}\to Y$ to an analytic space and an open subset $V\subset Y$, we write $\pi^{-1}(V)=\mathcal{X}\times_Y V$, an open substack of $\mathcal{X}$.

Let $\mathcal{X}$ be an analytic stack with an atlas $u\colon U\to\mathcal{X}$, and let $s,t\colon R=U\times_{\mathcal{X}}U\rightrightarrows U$ be the two projections, which are smooth.

\begin{definition}
    A \textbf{coherent sheaf} on $\mathcal{X}$ is a coherent sheaf $\mathcal{F}_U$ on $U$ together with an isomorphism $\alpha\colon s^*\mathcal{F}_U\to t^*\mathcal{F}_U$ satisfying the cocycle condition on $R\times_U R$. Morphisms are morphisms of sheaves on $U$ compatible with $\alpha$. We denote the resulting category by $\Coh(\mathcal{X})$.
\end{definition}

The category $\Coh(\mathcal{X})$ is abelian, and up to canonical equivalence it does not depend on the choice of the atlas, and exactness can be checked on it. The global sections of $\mathcal{F}\in\Coh(\mathcal{X})$ are $\Gamma(\mathcal{X},\mathcal{F})=\{\xi\in\mathcal{F}_U(U)\mid\alpha(s^*\xi)=t^*\xi\}$, and for a morphism $\pi\colon\mathcal{X}\to Y$ to an analytic space, $\pi_*\mathcal{F}$ is the sheaf of $\mathcal{O}_Y$-modules $V\mapsto\Gamma(\pi^{-1}(V),\mathcal{F})$. Closed substacks $\mathcal{Z}\subset\mathcal{X}$ correspond to coherent ideal sheaves $\mathcal{I}_{\mathcal{Z}}\subset\mathcal{O}_{\mathcal{X}}$, with $\mathcal{O}_{\mathcal{Z}}=\mathcal{O}_{\mathcal{X}}/\mathcal{I}_{\mathcal{Z}}$.

Next, we give a typical example of analytic stacks. Let $G$ be a complex Lie group and $X$ a $G$-space.

\begin{definition}
    The \textbf{quotient stack} $[X/G]$ is the stack whose objects over an analytic space $T$ are pairs $(P\to T,\ \varphi\colon P\to X)$, where $P\to T$ is a principal $G$-bundle and $\varphi$ is a $G$-equivariant holomorphic map; morphisms are isomorphisms of principal $G$-bundles compatible with the maps to $X$. We denote by $p\colon X\to[X/G]$ the morphism given by the trivial bundle $G\times X\to X$ and the action map $G\times X\to X$.
\end{definition}

We recall some basic properties of quotient stacks.

\begin{proposition}\label{prop:quotientstack}
    Let $G$ be a complex reductive group and $X$ be a $G$-space.
    \begin{enumerate}[label=(\roman*)]
        \item $[X/G]$ is an analytic stack, and $p\colon X\to[X/G]$ is a principal $G$-bundle; in particular it is an atlas. Moreover $X\times_{[X/G]}X\simeq G\times X$, with the two projections corresponding to $\mathrm{pr}_2$ and the action $\sigma$.
        \item For every analytic space $Z$, the map $\psi\mapsto\psi\circ p$ is a bijection between morphisms $[X/G]\to Z$ and $G$-invariant holomorphic maps $X\to Z$.
        \item Let $\phi\colon X\to Y$ be a $G$-invariant holomorphic map with induced morphism $\pi\colon[X/G]\to Y$, and let $f\colon Y'\to Y$ be a holomorphic map. Let $G$ act on $Y'\times_Y X$ through the second factor. Then there is an isomorphism
        \[Y'\times_Y[X/G]\simeq[(Y'\times_Y X)/G]\]
        over $Y'$. In particular, $\pi^{-1}(V)\simeq[\phi^{-1}(V)/G]$ for every open subset $V\subset Y$.
        \item The map $X'\mapsto[X'/G]$ is a bijection between $G$-invariant open (resp.\ closed) analytic subspaces of $X$ and open (resp.\ closed) substacks of $[X/G]$. Consequently $|[X/G]|$ is the orbit space $|X|/G$ with the quotient topology, and the closed points of $[X/G]$ correspond to the closed $G$-orbits in $X$.
        \item There is an equivalence $\Coh([X/G])\simeq\Coh^G(X)$, under which $\Gamma([X/G],\mathcal{F})=\mathcal{F}(X)^G$ and, in the situation of (iii), $\pi_*\mathcal{F}=(\phi_*\mathcal{F})^G$. Closed substacks of $[X/G]$ correspond to $G$-invariant coherent ideal sheaves on $X$.
    \end{enumerate}
\end{proposition}

\begin{proof}
    (i), (iv) and (v) are standard.

    (ii) If $\psi\colon[X/G]\to Z$ is a morphism, then $\psi\circ p$ is $G$-invariant. Conversely, let $g\colon X\to Z$ be $G$-invariant. For an object $(P\to T,\varphi)$ of $[X/G](T)$, the map $g\circ\varphi\colon P\to Z$ is $G$-invariant, so it descends uniquely to a map $T\to Z$ by Lemma~\ref{lem:principal}. This defines a morphism $[X/G]\to Z$, and the two constructions are inverse to each other by uniqueness of descent.

    (iii) Let $T$ be an analytic space. An object of $(Y'\times_Y[X/G])(T)$ is a triple $(u\colon T\to Y',\ P\to T,\ \varphi\colon P\to X)$, where $(P\to T,\varphi)$ is an object of $[X/G](T)$, such that $f\circ u=\overline{\phi\circ\varphi}$; here $\overline{\phi\circ\varphi}\colon T\to Y$ is the map descended from the $G$-invariant map $\phi\circ\varphi\colon P\to Y$ (since $Y$ is an analytic space, the $2$-isomorphism in the $2$-fiber product is an equality). A morphism of such triples is an isomorphism of principal $G$-bundles over $T$ compatible with the maps $\varphi$, with $u$ fixed.

    An object of $[(Y'\times_Y X)/G](T)$ is a principal $G$-bundle $P\to T$ together with a $G$-equivariant map $P\to Y'\times_Y X$, i.e.\ a pair $(\psi_1\colon P\to Y',\ \psi_2\colon P\to X)$ with $\psi_1$ being $G$-invariant and $\psi_2$ being $G$-equivariant such that $f\circ\psi_1=\phi\circ\psi_2$. Since $\psi_1$ is $G$-invariant, it descends to $\overline{\psi_1}\colon T\to Y'$, and by uniqueness of descent (Lemma~\ref{lem:principal}), $f\circ\psi_1=\phi\circ\psi_2$ holds if and only if $f\circ\overline{\psi_1}=\overline{\phi\circ\psi_2}$.

    Thus $(P,\psi_1,\psi_2)\mapsto(\overline{\psi_1},P,\psi_2)$ defines a functor $[(Y'\times_Y X)/G](T)\to(Y'\times_Y[X/G])(T)$ with inverse $(u,P,\varphi)\mapsto(P,\ u\circ(P\to T),\ \varphi)$. Both functors are the identity on morphisms, and both are compatible with pullback along maps $T'\to T$ and with the projections to $Y'$. This gives the desired isomorphism over $Y'$.
\end{proof}

\section{Analytic Good Moduli Spaces}\label{sec:agms}

We are now ready to define our own notion of \textit{analytic good moduli spaces}. Before that, let us recall the definition of good moduli spaces \cite{Alper}.

\begin{definition}\label{def:gms}
    A quasi-compact morphism $\pi\colon\mathcal{X}\to Y$ from an algebraic stack to an algebraic space is called a \textbf{good moduli space} if 
    \begin{enumerate}[label=(\roman*)]
        \item $\mathcal{O}_{Y}\to\pi_*\mathcal{O}_{\mathcal{X}}$ is an isomorphism;
        \item $\pi_*\colon\Qcoh(\mathcal{X})\to\Qcoh(Y)$ is exact.
    \end{enumerate}
\end{definition}

\subsection{Definition and relation to analytic Hilbert quotients}

\begin{definition}\label{def:agms}
    A morphism $\pi\colon\mathcal X\to Y$ from an analytic stack to an analytic space is called an \textbf{analytic good moduli space} if $Y$ can be covered by Stein open subsets $\{U_i\}$ such that for each $i$
    \begin{enumerate}[label=(\roman*)]
        \item there is an isomorphism $\pi^{-1}(U_i)\simeq[X_i/G_i]$ for some Stein space $X_i$ with a holomorphic action of a complex reductive group $G_i$;
        \item under this isomorphism, the composite
        \[\phi_i\colon X_i\xrightarrow{\ p_i\ }[X_i/G_i]\simeq\pi^{-1}(U_i)\xrightarrow{\ \pi\ }U_i\]
        is an analytic Hilbert quotient.
\end{enumerate}
We call such a datum $(U_i,X_i,G_i)$ a \textbf{local quotient chart} of $\pi$.
\end{definition}

\begin{remark}\label{rem:charts}
    \begin{enumerate}[label=(\roman*)]
        \item By Proposition~\ref{prop:hilbertproperties}(v), condition (ii) is equivalent to the existence of an isomorphism $U_i\simeq X_i\quot G_i$ making the diagram
        \begin{center}
        \begin{tikzcd}
            {[X_i/G_i]}\arrow[r, "\sim"]\arrow[d]&\pi^{-1}(U_i)\arrow[d, "\pi"]\\
            X_i\quot G_i&U_i\arrow[l, "\sim"']
        \end{tikzcd}
        \end{center}
        commute. Note that $G_i$ may vary from chart to chart.
        \item If $(U_i,X_i,G_i)$ is a local quotient chart and $V\subset U_i$ is a Stein open subset, then $(V,\phi_i^{-1}(V),G_i)$ is again a local quotient chart, by Lemma~\ref{lem:steinbasic}, Proposition~\ref{prop:hilbertproperties}(i) and Proposition~\ref{prop:quotientstack}(iii). Hence the open subsets of $Y$ underlying local quotient charts form a basis of the topology of $Y$, and being an analytic good moduli space is local on $Y$.
    \end{enumerate}
\end{remark}

We now show that the notion of analytic good moduli spaces is exactly an extension of analytic Hilbert quotients.

\begin{proposition}\label{prop:hilberttoagms}
    Let $X$ be a $G$-space, and let $\phi\colon X\to Y$ be an analytic Hilbert quotient. Then the induced morphism $\pi\colon[X/G]\to Y$ is an analytic good moduli space.
\end{proposition}

\begin{proof}
    Since $\phi$ is $G$-invariant, it induces $\pi\colon[X/G]\to Y$ by Proposition~\ref{prop:quotientstack}(ii). As $\phi$ is locally Stein, $Y$ has a cover by Stein open subsets $\{V_i\}$ such that each $\phi^{-1}(V_i)$ is Stein. By Proposition~\ref{prop:quotientstack}(iii), $\pi^{-1}(V_i)\simeq[\phi^{-1}(V_i)/G]$, and $\phi^{-1}(V_i)\to V_i$ is an analytic Hilbert quotient by Proposition~\ref{prop:hilbertproperties}(i). Hence $(V_i,\phi^{-1}(V_i),G)$ are local quotient charts.
\end{proof}

\begin{theorem}\label{thm:agmsiffhilbert}
    Let $G$ be a complex reductive group acting holomorphically on an analytic space $X$, and let $\phi\colon X\to Y$ be a $G$-invariant holomorphic map, with induced morphism $\pi\colon[X/G]\to Y$. Then $\pi$ is an analytic good moduli space if and only if $\phi$ is an analytic Hilbert quotient.
\end{theorem}

\begin{proof}
    ($\Leftarrow$) This is Proposition~\ref{prop:hilberttoagms}.

    ($\Rightarrow$) Let $(U,Z,H)$ be a local quotient chart of $\pi$, with analytic Hilbert quotient $q\colon Z\to U$. Put $X_U=\phi^{-1}(U)$; it is a $G$-invariant open subset of $X$, and $\pi^{-1}(U)\simeq[X_U/G]$ by Proposition~\ref{prop:quotientstack}(iii). Thus $[X_U/G]\simeq[Z/H]$ over $U$. Let $P=X_U\times_{[X_U/G]}Z$, so that we have the diagram
    \[\begin{tikzcd}
    P\arrow[r]\arrow[d] & X_U\arrow[d]\arrow[r] & X\arrow[d]\\
    Z\arrow[r] & {[Z/H]\simeq[X_U/G]}\arrow[r]\arrow[d] & {[X/G]}\arrow[d]\\
    & U\arrow[r] & Y
    \end{tikzcd}\]
    in which all squares are cartesian. Since $P\to Z$ is the base change of $X_U\to[X_U/G]$, it is a principal $G$-bundle by Proposition~\ref{prop:quotientstack}(i); similarly $P\to X_U$ is a principal $H$-bundle. The $G$- and $H$-actions on $P$ commute, since they are induced from the actions on the factors $X_U$ and $Z$; the map $P\to X_U$ is $G$-equivariant and $H$-invariant, and $P\to Z$ is $H$-equivariant and $G$-invariant.

    We first show that $X_U$ is Stein. Since $Z$ is Stein and $P\to Z$ is a principal $G$-bundle, $P$ is Stein by Lemma~\ref{lem:principal}. Since $P\to X_U$ is a principal $H$-bundle, $X_U$ is Stein by Lemma~\ref{lem:principal} again. Hence $\phi$ is locally Stein.

    Next, let $r\colon P\to U$ be the composite. For every open subset $W\subset U$, applying Lemma~\ref{lem:principal} to both bundles and using that the actions commute, we get
    \[\mathcal{O}(\phi^{-1}W)^G=\left(\mathcal{O}(r^{-1}W)^H\right)^G=\mathcal{O}(r^{-1}W)^{G\times H}=\left(\mathcal{O}(r^{-1}W)^G\right)^H=\mathcal{O}(q^{-1}W)^H=\mathcal{O}(W),\]
    where the last equality holds because $q$ is an analytic Hilbert quotient. Thus $(\phi_*\mathcal{O}_X)^G|_U=\mathcal{O}_U$.

    Since the local quotient charts cover $Y$, $\phi$ is locally Stein with $(\phi_*\mathcal{O}_X)^G=\mathcal{O}_Y$; that is, $\phi$ is an analytic Hilbert quotient.
\end{proof}

\begin{proposition}\label{prop:exact}
    Let $\pi\colon\mathcal{X}\to Y$ be an analytic good moduli space. Then
    \begin{enumerate}[label=(\roman*)]
        \item the natural map $\mathcal{O}_Y\to\pi_*\mathcal{O}_{\mathcal{X}}$ is an isomorphism;
        \item for every coherent sheaf $\mathcal{F}$ on $\mathcal{X}$, the sheaf $\pi_*\mathcal{F}$ is a coherent $\mathcal{O}_Y$-module;
        \item the functor $\pi_*\colon\Coh(\mathcal{X})\to\Coh(Y)$ is exact.
    \end{enumerate}
\end{proposition}

\begin{proof}
    All statements are local on $Y$, so we may assume that $\mathcal{X}=[X/G]$ for a Stein $G$-space $X$ and that $\pi$ is induced by an analytic Hilbert quotient $\phi\colon X\to Y$. By Proposition~\ref{prop:quotientstack}(v), $\Coh(\mathcal{X})\simeq\Coh^G(X)$ and $\pi_*\mathcal{F}=(\phi_*\mathcal{F})^G$. Then (i) is condition (ii) of Definition~\ref{def:hilbertquotient}, (ii) is Theorem~\ref{thm:coherence}(ii), and (iii) is Proposition~\ref{prop:invariantsexact}.
\end{proof}

\begin{remark}\label{rem:alper}
    In the analytic setting, quasi-coherent sheaves are not well-behaved, which is why we use the local description of Definition~\ref{def:agms} instead. Proposition~\ref{prop:exact} shows that an analytic good moduli space satisfies the analogue of Alper's conditions for coherent sheaves (cf. Definition \ref{def:gms}). In the algebraic setting, the fact that a good moduli space is \'etale locally of the form $[\operatorname{Spec}A/G]\to\operatorname{Spec}A^G$ is the local structure theorem of \cite{AHR}.
\end{remark}

\subsection{Properties of analytic good moduli spaces}

We show some basic properties of analytic good moduli spaces here. We begin with stability under base change. In order to show it, we prepare the following lemma.

\begin{lemma}\label{lem:tensor}
    Let $p\colon X\to S$ and $q\colon Y\to S$ be holomorphic maps of Stein spaces.
    \begin{enumerate}[label=(\roman*)]
        \item The restriction $\mathcal{O}(X\times Y)\to\mathcal{O}(X\times_S Y)$ induces an isomorphism
        \[\mathcal{O}(X)\hotimes_{\mathcal{O}(S)}\mathcal{O}(Y)\simeq\mathcal{O}(X\times_S Y).\]
        \item Let $G$ be a complex reductive group acting holomorphically on $Y$ such that $q$ is $G$-invariant, and let $G$ act on $X\times_S Y$ through the second factor. Then the isomorphism in (i) restricts to an isomorphism
        \[\mathcal{O}(X)\hotimes_{\mathcal{O}(S)}\mathcal{O}(Y)^G\simeq\mathcal{O}(X\times_S Y)^G.\]
    \end{enumerate}
\end{lemma}

\begin{proof}
    We use $\mathcal{O}(X\times Y)=\mathcal{O}(X)\hotimes\mathcal{O}(Y)$ (Proposition~\ref{prop:tensor}).

    (i) By Definition~\ref{def:relativetensor}, $\mathcal{O}(X)\hotimes_{\mathcal{O}(S)}\mathcal{O}(Y)$ is the quotient of $\mathcal{O}(X)\hotimes\mathcal{O}(Y)$ by
    \[M\coloneqq\overline{\operatorname{span}}\{p^*s f\otimes g-f\otimes q^*s\, g \mid f\in\mathcal{O}(X),\ g\in\mathcal{O}(Y),\ s\in\mathcal{O}(S)\},\]
    which is the closed ideal generated by the elements $h_s\coloneqq p^*s\otimes 1-1\otimes q^*s$, $s\in\mathcal{O}(S)$. By Cartan's Theorem B, the restriction $\mathcal{O}(X\times Y)\to\mathcal{O}(X\times_S Y)$ is surjective with kernel $\mathcal{K}=H^0(X\times Y,\mathcal{J})$, where $\mathcal{J}$ is the ideal sheaf of $X\times_S Y=(p\times q)^{-1}(\Delta_S)$. So it suffices to show that $M=\mathcal{K}$.

    We claim that the ideal sheaf $\mathcal{I}_{\Delta_S}\subset\mathcal{O}_{S\times S}$ is generated by the sections $\delta_s=s\otimes1-1\otimes s$, $s\in\mathcal{O}(S)$. At $(a,b)$ with $a\neq b$, choose $s$ with $s(a)\neq s(b)$; then $\delta_s$ is a unit there. At $(a,a)$, by Cartan's Theorem A choose $s_1,\dots,s_m\in\mathcal{O}(S)$ whose germs generate $\mathfrak{m}_a$; then $(s_1,\dots,s_m)$ is a closed embedding of a neighborhood of $a$ into an open subset of $\mathbb{C}^m$, so near $(a,a)$ the diagonal $\Delta_S$ is cut out of $S\times S$ by the pullback of $\Delta_{\mathbb{C}^m}$, i.e.\ by $\delta_{s_1},\dots,\delta_{s_m}$. Pulling back along $p\times q$, the sheaf $\mathcal{J}$ is generated by the $h_s=(p\times q)^*\delta_s$. Thus $M$ is a closed ideal contained in $\mathcal{K}$ which generates $\mathcal{J}$ at every point, and $M=\mathcal{K}$ by Theorem~\ref{thm:closure}.

    (ii) Since $q$ is $G$-invariant, $X\times_S Y\subset X\times Y$ is $G$-invariant and $q^*\mathcal{O}(S)\subset\mathcal{O}(Y)^G$, so $\mathcal{O}(Y)^G$ is a closed $\mathcal{O}(S)$-submodule of $\mathcal{O}(Y)$. Since $G$ is reductive, $K$-invariant holomorphic functions are already $G$-invariant, where $K$ is a maximal compact subgroup of $G$. Let $R$ denote the Reynolds operator of $\mathcal{O}(X\times Y)$ (average over $K$), a continuous projection onto the $G$-invariants. On $\mathcal{O}(X\times Y)=\mathcal{O}(X)\hotimes\mathcal{O}(Y)$ we have $R=\mathrm{id}\hotimes R_Y$, where $R_Y$ is the Reynolds operator of $\mathcal{O}(Y)$. Since $R_Y$ is a continuous projection onto $\mathcal{O}(Y)^G$, the image of $\mathrm{id}\hotimes R_Y$ is $\mathcal{O}(X)\hotimes\mathcal{O}(Y)^G$, hence
    \[\mathcal{O}(X\times Y)^G=\mathcal{O}(X)\hotimes\mathcal{O}(Y)^G.\]
    Moreover $R$ commutes with the restriction $\mathcal{O}(X\times Y)\to\mathcal{O}(X\times_S Y)$ because $X\times_S Y$ is $G$-invariant. So, lifting $h\in\mathcal{O}(X\times_S Y)^G$ to $H\in\mathcal{O}(X\times Y)$ and applying $R$, we get a surjection $\mathcal{O}(X\times Y)^G\twoheadrightarrow\mathcal{O}(X\times_S Y)^G$ with kernel $\mathcal{K}^G$. Therefore
    \[\mathcal{O}(X\times_S Y)^G=\big(\mathcal{O}(X)\hotimes\mathcal{O}(Y)^G\big)/\mathcal{K}^G,\]
    and it remains to show that $\mathcal{K}^G$ equals
    \[N=\overline{\operatorname{span}}\{p^*s f\otimes g-f\otimes q^*s\, g \mid f\in\mathcal{O}(X),\ g\in\mathcal{O}(Y)^G,\ s\in\mathcal{O}(S)\}.\]
    Clearly $N\subset\mathcal{K}^G$. Conversely, $R(\mathcal{K})\subset\mathcal{K}^G$ and $R$ is the identity on $\mathcal{K}^G$, so $\mathcal{K}^G=R(\mathcal{K})$. Since $R_Y$ is $\mathcal{O}(S)$-linear ($q^*s$ being $G$-invariant),
    \[R\big(p^*s f\otimes g-f\otimes q^*s\, g\big)=p^*s f\otimes R_Y g-f\otimes q^*s\, R_Y g\in N,\]
    so the description $\mathcal{K}=M$ from (i) and the continuity of $R$ give $R(\mathcal{K})\subset N$. Hence $\mathcal{K}^G=N$.
\end{proof}

We are ready to show that analytic good moduli spaces are stable under base change.

\begin{proposition}\label{prop:basechange}
    Let $\pi\colon\mathcal{X}\to Y$ be an analytic good moduli space and let $f\colon Y'\to Y$ be a holomorphic map of analytic spaces. Then the base change $\pi_{Y'}\colon\mathcal{X}\times_Y Y'\to Y'$ is also an analytic good moduli space.
\end{proposition}

\begin{proof}
    Let $(U,X,G)$ be a local quotient chart of $\pi$ with analytic Hilbert quotient $\phi\colon X\to U$, and let $W\subset f^{-1}(U)$ be a Stein open subset. Since such $W$ cover $Y'$, it suffices to show that $(W,\ W\times_U X,\ G)$ is a local quotient chart of $\pi_{Y'}$, where $G$ acts through the second factor.

    First, $W\times_U X$ is a closed subspace of $W\times X$, hence Stein. By Proposition~\ref{prop:quotientstack}(iii),
    \[\pi_{Y'}^{-1}(W)=W\times_U\pi^{-1}(U)\simeq W\times_U[X/G]\simeq[(W\times_U X)/G]\]
    over $W$, so we have the cartesian diagram
    \[\begin{tikzcd}
        W\times_U X\arrow[r]\arrow[d]&X\arrow[d, "p"]\\
        {[(W\times_U X)/G]}\arrow[r]\arrow[d]&{[X/G]}\arrow[d, "\pi"]\\
        W\arrow[r, "f"']&U
    \end{tikzcd}\]
    and it remains to show that the projection $\mathrm{pr}_1\colon W\times_U X\to W$ is an analytic Hilbert quotient.

    The map $\phi^*\colon\mathcal{O}(U)\to\mathcal{O}(X)^G$ is a continuous bijection of Fr\'echet spaces, hence an isomorphism of topological $\mathcal{O}(U)$-modules by the open mapping theorem. Applying Lemma~\ref{lem:tensor}(ii) to $W\to U\leftarrow X$, and then Lemma~\ref{lem:tensor}(i) to $W\to U\leftarrow U$, we get
    \begin{equation}\label{globalsecoffibprod}
        \mathcal{O}(W\times_U X)^G\simeq\mathcal{O}(W)\hotimes_{\mathcal{O}(U)}\mathcal{O}(X)^G\simeq\mathcal{O}(W)\hotimes_{\mathcal{O}(U)}\mathcal{O}(U)\simeq\mathcal{O}(W\times_U U)=\mathcal{O}(W),
    \end{equation}
    and the composite isomorphism $\mathcal{O}(W)\to\mathcal{O}(W\times_U X)^G$ is $\mathrm{pr}_1^*$.

    Since $W\times_U X$ is Stein, the quotient $q\colon W\times_U X\to Q\coloneqq(W\times_U X)\quot G$ of Theorem~\ref{thm:steinquotient} exists, $Q$ is Stein and $\mathcal{O}(Q)=\mathcal{O}(W\times_U X)^G$. The map $\mathrm{pr}_1$ is $G$-invariant, so it factors as $h\circ q$ with $h\colon Q\to W$. This is a holomorphic map between Stein spaces whose pullback on global sections is the isomorphism \eqref{globalsecoffibprod}, so $h$ is an isomorphism by Theorem~\ref{thm:benoist}. Hence $\mathrm{pr}_1$ is an analytic Hilbert quotient.
\end{proof}

Next, we show other properties that are parallel to those of good moduli spaces in the algebraic setting.

\begin{lemma}\label{lem:closedsubstack}
    Let $\pi\colon\mathcal{X}\to Y$ be an analytic good moduli space and let $\mathcal{Z}\subset\mathcal{X}$ be a closed substack with ideal sheaf $\mathcal{I}_{\mathcal{Z}}$. Then $\pi_*\mathcal{I}_{\mathcal{Z}}=\ker(\mathcal{O}_Y\to\pi_*\mathcal{O}_{\mathcal{Z}})$ is a coherent ideal sheaf of $\mathcal{O}_Y$. Let $\im\mathcal{Z}\subset Y$ be the closed analytic subspace it defines. Then $\pi|_{\mathcal{Z}}$ factors through $\im\mathcal{Z}$, and $\pi|_{\mathcal{Z}}\colon\mathcal{Z}\to\im\mathcal{Z}$ is an analytic good moduli space.
\end{lemma}

\begin{proof}
    Applying Proposition~\ref{prop:exact} to $0\to\mathcal{I}_{\mathcal{Z}}\to\mathcal{O}_{\mathcal{X}}\to\mathcal{O}_{\mathcal{Z}}\to0$, we obtain an exact sequence of coherent sheaves
    \[0\to\pi_*\mathcal{I}_{\mathcal{Z}}\to\mathcal{O}_Y\to\pi_*\mathcal{O}_{\mathcal{Z}}\to0.\]
    Hence $\pi_*\mathcal{I}_{\mathcal{Z}}$ is a coherent ideal and
    \begin{equation}\label{eq:imZ}
        \mathcal{O}_{\im\mathcal{Z}}=\mathcal{O}_Y/\pi_*\mathcal{I}_{\mathcal{Z}}\simeq\pi_*\mathcal{O}_{\mathcal{Z}}.
    \end{equation}

    Let $(U,X,G)$ be a local quotient chart of $\pi$ with analytic Hilbert quotient $\phi\colon X\to U$. By Proposition~\ref{prop:quotientstack}(iv) and (v), $\mathcal{Z}\cap\pi^{-1}(U)\simeq[Z/G]$, where $Z\subset X$ is the $G$-invariant closed analytic subspace whose ideal sheaf $\mathcal{I}_Z$ corresponds to $\mathcal{I}_{\mathcal{Z}}$; as a closed subspace of $X$, $Z$ is Stein. Put $W=U\cap\im\mathcal{Z}$; as a closed subspace of $U$, $W$ is Stein.
    \[\begin{tikzcd}
        Z \arrow[r, hook] \arrow[d] \arrow[dr, phantom, "\square"]& X \arrow[d, "p"]\\
        {[Z/G]} \arrow[r, hook] \arrow[d, "\pi|_{\mathcal{Z}}"'] & {[X/G]} \arrow[d, "\pi"] \\
        W \arrow[r, hook]& U
    \end{tikzcd}\]
    The ideal sheaf of $W$ in $U$ is $(\phi_*\mathcal{I}_Z)^G$, whose sections restrict to zero on $Z$. Hence $\phi|_Z\colon Z\to U$ factors through a $G$-invariant holomorphic map $\phi_Z\colon Z\to W$, and therefore $\pi|_{\mathcal{Z}}$ factors through $\im\mathcal{Z}$. By \eqref{eq:imZ} and Proposition~\ref{prop:quotientstack}(v),
    \[\mathcal{O}_W\simeq(\pi_*\mathcal{O}_{\mathcal{Z}})|_U=((\phi_Z)_*\mathcal{O}_Z)^G.\]
    Moreover $\phi_Z$ is locally Stein: if $W'\subset W$ is a Stein open subset, then $\phi_Z^{-1}(W')$ is Stein by Lemma~\ref{lem:steinbasic}. Thus $\phi_Z$ is an analytic Hilbert quotient, and $(W,Z,G)$ is a local quotient chart of $\pi|_{\mathcal{Z}}\colon\mathcal{Z}\to\im\mathcal{Z}$. Since the subsets $W$ cover $\im\mathcal{Z}$, we are done.
\end{proof}

\begin{proposition}\label{prop:main}
    Let $\pi\colon\mathcal{X}\to Y$ be an analytic good moduli space. Then
    \begin{enumerate}[label=(\roman*)]
        \item $\pi$ is surjective;
        \item for every closed substack $\mathcal{Z}\subset\mathcal{X}$, the image $\pi(|\mathcal{Z}|)=|\im\mathcal{Z}|$ is a closed analytic subset of $Y$. Moreover, if $\mathcal{Z}_1,\,\mathcal{Z}_2\subset\mathcal{X}$ are closed substacks, then $\im(\mathcal{Z}_1\cap\mathcal{Z}_2)=\im\mathcal{Z}_1\cap\im\mathcal{Z}_2$ as closed subspaces of $Y$. In particular, disjoint closed substacks have disjoint images;
        \item $\pi$ induces a bijection between the closed points in $\mathcal{X}$ and the points in $Y$;
        \item $\pi$ is universal for morphisms to analytic spaces, i.e.\ every morphism $\psi\colon\mathcal{X}\to Z$ to an analytic space $Z$ factors uniquely as $\psi=f\circ\pi$ where $f\colon Y\to Z$.
    \end{enumerate}
\end{proposition}

\begin{proof}
    \begin{enumerate}[label=(\roman*)]
        \item Let $(U,X,G)$ be a local quotient chart with analytic Hilbert quotient $\phi=\pi\circ p\colon X\to U$. By Proposition~\ref{prop:hilbertproperties}(ii), $\phi$ is surjective, so $U$ lies in the image of $\pi$. Since such $U$ cover $Y$, $\pi$ is surjective.
        \item By Lemma~\ref{lem:closedsubstack}, $\pi|_{\mathcal{Z}}\colon\mathcal{Z}\to\im\mathcal{Z}$ is an analytic good moduli space. Together with the surjectivity in (i), $\pi(|\mathcal{Z}|)=|\im\mathcal{Z}|$ is a closed subspace of $Y$.

        Let $\mathcal{I}_1,\,\mathcal{I}_2$ be two coherent ideal sheaves of $\mathcal{O}_{\mathcal{X}}$ corresponding to closed substacks $\mathcal{Z}_1,\,\mathcal{Z}_2$. Since $(\mathcal{I}_1+\mathcal{I}_2)/\mathcal{I}_1\simeq\mathcal{I}_2/(\mathcal{I}_1\cap\mathcal{I}_2)$ and $\pi_*$ is exact on coherent sheaves (Proposition~\ref{prop:exact}), we have the commutative diagram with exact row
        \[\begin{tikzcd}
            && \pi_*\mathcal{I}_2\arrow[d]\arrow[dr, two heads] && \\
            0\arrow[r] & \pi_*\mathcal{I}_1\arrow[r] & \pi_*(\mathcal{I}_1+\mathcal{I}_2)\arrow[r] & \pi_*\mathcal{I}_2/\pi_*(\mathcal{I}_1\cap\mathcal{I}_2)\arrow[r] & 0
        \end{tikzcd}\]
        For a local section $s$ of $\pi_*(\mathcal{I}_1+\mathcal{I}_2)$, we can locally choose a section $t$ of $\pi_*\mathcal{I}_2$ with the same image in $\pi_*\mathcal{I}_2/\pi_*(\mathcal{I}_1\cap\mathcal{I}_2)$; then $s-t$ is a section of $\pi_*\mathcal{I}_1$. We get $\pi_*(\mathcal{I}_1+\mathcal{I}_2)=\pi_*\mathcal{I}_1+\pi_*\mathcal{I}_2$. Since $\pi_*(\mathcal{I}_1+\mathcal{I}_2)$ defines $\im(\mathcal{Z}_1\cap\mathcal{Z}_2)$, we get $\im(\mathcal{Z}_1\cap\mathcal{Z}_2)=\im\mathcal{Z}_1\cap\im\mathcal{Z}_2$.
        \item Let $x\in|\mathcal{X}|$ and $y=\pi(x)$. The closure of $x$ lies in the closed fiber $\pi^{-1}(y)$, so $x$ is closed in $|\mathcal{X}|$ if and only if it is closed in $|\pi^{-1}(V)|$ for some (equivalently, any) open $V\ni y$. Hence it suffices to show the statement for a local quotient chart, i.e.\ for $\pi\colon[X/G]\to Y$ induced by an analytic Hilbert quotient $\phi\colon X\to Y$. By Proposition~\ref{prop:quotientstack}(iv), a closed point of $[X/G]$ is a closed $G$-orbit in $X$, and by Proposition~\ref{prop:hilbertproperties}(ii), each fiber of $\phi$ contains exactly one closed orbit. Hence every fiber of $\pi$ contains exactly one closed point, and $x\mapsto\pi(x)$ is a bijection between the closed points of $\mathcal{X}$ and the points of $Y$.
        \item We first show uniqueness. Let $W\subset Y$ be open and let $f,f'\colon W\to Z$ satisfy $f\circ\pi=f'\circ\pi$ on $\pi^{-1}(W)$. Since $\pi$ is surjective by (i), $f$ and $f'$ agree as maps of topological spaces, and since $\mathcal{O}_Y\to\pi_*\mathcal{O}_{\mathcal{X}}$ is injective by Proposition~\ref{prop:exact}(i), they agree on structure sheaves. Hence $f=f'$. Consequently factorizations over local quotient charts glue, and it suffices to show existence for $\pi\colon[X/G]\to Y$ induced by an analytic Hilbert quotient $\phi\colon X\to Y$.

        Let $\psi\colon[X/G]\to Z$ be a morphism and $p\colon X\to[X/G]$ the atlas, so that $\phi=\pi\circ p$. By Proposition~\ref{prop:quotientstack}(ii), $\psi\circ p\colon X\to Z$ is $G$-invariant, so by Proposition~\ref{prop:hilbertproperties}(iv) there is a unique $f\colon Y\to Z$ with $\psi\circ p=f\circ\phi=f\circ\pi\circ p$. By Proposition~\ref{prop:quotientstack}(ii) again, this implies $\psi=f\circ\pi$.
\end{enumerate}
\end{proof}

\begin{corollary}\label{cor:unique}
    An analytic good moduli space of an analytic stack $\mathcal{X}$ is unique up to unique isomorphism: if $\pi\colon\mathcal{X}\to Y$ and $\pi'\colon\mathcal{X}\to Y'$ are analytic good moduli spaces, then there is a unique isomorphism $f\colon Y\to Y'$ with $\pi'=f\circ\pi$.
\end{corollary}

This follows from Proposition~\ref{prop:main}(iv).

\section{Analytification of Good Moduli Spaces}\label{sec:analytification}

In this section, all algebraic stacks are assumed to be of finite type over $\mathbb{C}$ with affine diagonal, and algebraic spaces and schemes are assumed to be separated of finite type over $\mathbb{C}$. We consider the analytification $\mathcal{X}^{an}$ of $\mathcal{X}$ which is an analytic stack \cite{Boivin}. We wish to compare the good moduli space of $\mathcal{X}$ with the analytic good moduli space of $\mathcal{X}^{an}$ (if it exists).

\subsection{Analytification of algebraic stacks}

We first recall the analytification of schemes. For a scheme $X$, consider a functor $\Phi\colon\An^{op}\to\mathsf{Set}$ defined by sending each analytic space $Y$ to the set $\mathrm{Hom}(Y,\,X)$ of all morphisms of locally $\mathbb{C}$-ringed spaces.

\begin{theorem}[{\cite[Exposé XII]{SGA1}}]\label{thm:anofsch}
    The functor $\Phi$ is representable by an analytic space $X^{an}$ with a morphism $\varphi\colon X^{an}\to X$. We say $X^{an}$ is \textbf{the analytic space associated to $X$} or \textbf{the analytification of $X$}. In addition, $\varphi$ induces a bijection of points in $X^{an}$ and the set of $\mathbb{C}$-points $X(\mathbb{C})$ of $X$. Moreover, for each $x\in X^{an}$, the morphism 
    \[\varphi_x\colon\mathcal{O}_{X,\,\varphi(x)}\to\mathcal{O}_{X^{an},\,x}\]
    induces an isomorphism
    \[\widehat{\varphi_x}\colon\widehat{\mathcal{O}_{X,\,\varphi(x)}}\xrightarrow{\sim}\widehat{\mathcal{O}_{X^{an},\,x}}\]
    after completion.
\end{theorem}

If we have a morphism of schemes $f\colon X\to Y$, then it induces a morphism of their analytifications $f^{an}\colon X^{an}\to Y^{an}$.

\begin{proposition}[{\cite[Exposé XII]{SGA1}}]\label{prop:fanprop}
    Let $f\colon X\to Y$ be a morphism of schemes. We have 
    \begin{enumerate}[label=(\roman*)]
        \item Analytification commutes with fiber product: $(X\times_Z Y)^{an}=X^{an}\times_{Z^{an}}Y^{an}$;
        \item $f$ is smooth (resp. \'etale, surjective, an open embedding, a closed embedding, an isomorphism) if and only if the induced morphism $f^{an}\colon X^{an}\to Y^{an}$ is.
        \item If $B\subset X$ is a constructible subset with Zariski closure $\overline{B}$, then $\overline{B}(\mathbb{C})$ is the closure of $B(\mathbb{C})$ in $X^{an}$.
    \end{enumerate}
\end{proposition}

Now, we know how to analytify a scheme. For an algebraic stack $\mathcal{X}$, we first find a smooth atlas $U\to\mathcal{X}$ for some scheme $U$, then $R\coloneqq U\times_{\mathcal{X}}U$ is a scheme (since we assume $\mathcal{X}$ has affine diagonal). We define the analytification of $\mathcal{X}$, $\mathcal{X}^{an}=[R^{an}\rightrightarrows U^{an}]$. Here we use Proposition \ref{prop:fanprop}(ii) to see that $R^{an}\rightrightarrows U^{an}$ are smooth. Note that $\mathcal{X}^{an}$ is independent of the choice of atlas (\cite[Lemma 2.6]{Boivin}) and is an analytic stack in the sense of Definition \ref{def:anstack}. We refer to \cite{Boivin} for details. If $Y$ is an algebraic space and $U\to Y$ is an \'etale atlas by a scheme, then $[R_U^{an}\rightrightarrows U^{an}]$ is an \'etale groupoid (Proposition \ref{prop:fanprop}(ii)) and $R_U^{an}\to U^{an}\times U^{an}$ is a closed embedding (since we assumed $Y$ is separated). Hence the quotient exists as a Hausdorff analytic space with countable topology, and it represents $Y^{an}$. We will always regard $Y^{an}$ as an analytic space.

\begin{proposition}\label{prop:anofalgstack}
    Let $\mathcal{X},\,\mathcal{Y},\,\mathcal{Z}$ be algebraic stacks.
    \begin{enumerate}[label=(\roman*)]
        \item Every morphism $f\colon\mathcal{X}\to\mathcal{Y}$ induces a morphism $f^{an}\colon\mathcal{X}^{an}\to\mathcal{Y}^{an}$ between their analytifications.
        \item For morphisms $\mathcal{X}\to\mathcal{Z}\leftarrow\mathcal{Y}$, $(\mathcal{X}\times_{\mathcal{Z}}\mathcal{Y})^{an}\simeq\mathcal{X}^{an}\times_{\mathcal{Z}^{an}}\mathcal{Y}^{an}$.
        \item Let $f\colon\mathcal{X}\to\mathcal{Y}$ be a representable separated morphism. Then $f^{an}$ is representable. If moreover $f$ is smooth (resp. \'etale, surjective, an open embedding, a closed embedding), then so is $f^{an}$. In particular, if $\mathcal{U}\subset\mathcal{X}$ is an open substack, then $\mathcal{U}^{an}\subset\mathcal{X}^{an}$ is an open substack.
        \item Let $G$ be a reductive group acting on a scheme $X$. Then $G^{an}$ is a complex reductive group acting holomorphically on $X^{an}$, and $[X/G]^{an}\simeq [X^{an}/G^{an}]$.
        \item The set $|\mathcal{X}^{an}|$ is the set of isomorphism classes of $\mathcal{X}(\mathbb{C})$. For $x\in\mathcal{X}(\mathbb{C})$ with stabilizer group $G_x$ (which is affine since $\mathcal{X}$ has affine diagonal), the automorphism group of $x$ in $\mathcal{X}^{an}$ is $G_x^{an}$. If $x$ is a closed point in $|\mathcal{X}|$, then $x$ is a closed point in $|\mathcal{X}^{an}|$.
    \end{enumerate}
\end{proposition}

\begin{proof}
    \begin{enumerate}[label=(\roman*)]
        \item Let $X\to\mathcal{X}$ and $Y\to\mathcal{Y}$ be atlases. Then $X'\coloneqq X\times_{\mathcal{Y}}Y\to X\to\mathcal{X}$ is also an atlas for $\mathcal{X}$. Let $R_{X'}\coloneqq X'\times_{\mathcal{X}}X'$. Then the projection $X'\to Y$ and the induced map $R_{X'}\to R_{Y}\coloneqq Y\times_{\mathcal{Y}}Y$ form a morphism of groupoids $[R_{X'}\rightrightarrows X']\to[R_{Y}\rightrightarrows Y]$ whose analytification is a morphism of analytic groupoids by Theorem \ref{thm:anofsch}, which induces a morphism of the associated analytic stacks.
        \item We fix an atlas $U\to\mathcal{Z}$ by a scheme, let $R\coloneqq U\times_{\mathcal{Z}} U$, so $\mathcal{Z}^{an}=[R^{an}\rightrightarrows U^{an}]$. Then $U^{an}\to\mathcal{Z}^{an}$ is an atlas and $R^{an}\simeq U^{an}\times_{\mathcal{Z}^{an}}U^{an}$. If we have two morphisms from schemes $a\colon S\to U$, $b\colon T\to U$, then we claim that 
        \begin{equation}\label{eq:fibprodofschoverstack}
            (S\times_{\mathcal{Z}}T)^{an}\simeq S^{an}\times_{\mathcal{Z}^{an}}T^{an}.
        \end{equation}
        Formally, 
        \[S\times_{\mathcal{Z}}T\simeq S\times_U(U\times_{\mathcal{Z}}U)\times_U T\simeq (S\times T)\times_{U\times U}R\]
        and similarly for the analytic version $S^{an}\times_{\mathcal{Z}^{an}}T^{an}\simeq (S^{an}\times T^{an})\times_{U^{an}\times U^{an}}R^{an}$. So (\ref{eq:fibprodofschoverstack}) follows from Proposition \ref{prop:fanprop}(i).

        Denote $\mathcal{W}=\mathcal{X}\times_{\mathcal{Z}}\mathcal{Y}$, choose atlases $X\to\mathcal{X}$, $Y\to\mathcal{Y}$, and put $W=X\times_{\mathcal{Z}}Y$. We may assume that $X\to\mathcal{X}\to\mathcal{Z}$ and $Y\to\mathcal{Y}\to\mathcal{Z}$ factor through $U$ by replacing $X,\,Y$ by $X\times_{\mathcal{Z}}U$, $Y\times_{\mathcal{Z}}U$.  Note that $W$ is an atlas of $\mathcal{W}$ since $W\to\mathcal{W}$ is the composition $X\times_{\mathcal{Z}}Y\to\mathcal{X}\times_{\mathcal{Z}}Y\to\mathcal{X}\times_{\mathcal{Z}}\mathcal{Y}$ where the first map is the base change of $X\to\mathcal{X}$ and the second is the base change of $Y\to\mathcal{Y}$ which are both smooth and surjective.

        We now claim that $R_W\coloneqq W\times_{\mathcal{W}}W\simeq R_X\times_{\mathcal{Z}}R_Y$ where $R_X\coloneqq X\times_{\mathcal{X}}X$ and $R_Y\coloneqq Y\times_{\mathcal{Y}}Y$. Let $T$ be a scheme. We check the $T$-point on both sides. A $T$-point of $W$ is a triple $(a,b,\varphi)$ with $a\in X(T),\,b\in Y(T)$, and $\varphi$ an isomorphism between the images of $a$ and $b$ in $\mathcal{Z}(T)$. A $T$-point of $R_{W}$ consists of two such triples $(a,b,\varphi)$, $(a',b',\varphi')$ together with an isomorphism between their images in $\mathcal{W}(T)$, i.e. a pair $(\alpha,\beta)$ where $\alpha$ is an isomorphism between the images of $a$ and $a'$ in $\mathcal{X}(T)$ and $\beta$ is an isomorphism between the images of $b$ and $b'$ in $\mathcal{Y}(T)$ satisfying 
        \begin{equation}\label{eq:compatibilityoffibprod}
            \varphi'\circ\alpha_{\mathcal{Z}}=\beta_{\mathcal{Z}}\circ\varphi,
        \end{equation}
        where $\alpha_{\mathcal{Z}}$, $\beta_{\mathcal{Z}}$ are the images of $\alpha$, $\beta$ in $\mathcal{Z}$. Now, $(a,a',\alpha)$ is a $T$-point of $R_X$ and $(b,b',\beta)$ is a $T$-point of $R_Y$, and (\ref{eq:compatibilityoffibprod}) says that $\varphi'$ is determined by $\varphi$, $\alpha$, and $\beta$. Hence such a $T$-point is the same as a triple $\left((a,a',\alpha),(b,b',\beta),\varphi\right)$, which is a $T$-point of $R_X\times_{\mathcal{Z}}R_Y$.
        
        By definition $\mathcal{W}^{an}$ is the stack associated to $[R_W^{an}\rightrightarrows W^{an}]$. By the case (\ref{eq:fibprodofschoverstack}), 
        \[W^{an}\simeq X^{an}\times_{\mathcal{Z}^{an}}Y^{an},\quad R_W^{an}\simeq R_X^{an}\times_{\mathcal{Z}^{an}}R_Y^{an}.\]
        On the other hand, the argument above also shows that $X^{an}\times_{\mathcal{Z}^{an}}Y^{an}$ is an atlas of $\mathcal{X}^{an}\times_{\mathcal{Z}^{an}}\mathcal{Y}^{an}$ with groupoid $[R_X^{an}\times_{\mathcal{Z}^{an}}R_Y^{an}\rightrightarrows X^{an}\times_{\mathcal{Z}^{an}}Y^{an}]$. Therefore, both sides are analytic stacks associated to the same groupoid, and hence they are isomorphic (\cite[Lemma 2.2]{Boivin}).
        \item Let $Y\to\mathcal{Y}$ be an atlas. Then $X\coloneqq \mathcal{X}\times_{\mathcal{Y}}Y$ is a separated algebraic space of finite type. By (ii), the base change of $f^{an}$ along $Y^{an}\to\mathcal{Y}^{an}$ is $X^{an}\to Y^{an}$. Let $T\to\mathcal{Y}^{an}$ be any morphism from an analytic space. Since $Y^{an}\to\mathcal{Y}^{an}$ is smooth and surjective, locally on $T$, the morphism $T\to\mathcal{Y}^{an}$ factors through $Y^{an}$. So locally, $\mathcal{X}^{an}\times_{\mathcal{Y}^{an}}T\simeq X^{an}\times_{Y^{an}}T$ is an analytic space. These analytic spaces glue to an analytic space over $T$, so $f^{an}$ is representable. The remaining properties are local on the target and stable under base change, so all follow from Proposition \ref{prop:fanprop}(ii).
        \item The action map analytifies by Proposition \ref{prop:fanprop}(i). The natural atlas $X\to [X/G]$ gives a groupoid $[G\times X\rightrightarrows X]$ given by the projection and the action. Hence $[X/G]^{an}$ is the analytic stack associated to $[G^{an}\times X^{an}\rightrightarrows X^{an}]$. By Proposition \ref{prop:quotientstack}(i), this is also the groupoid of the atlas $X^{an}\to[X^{an}/G^{an}]$. We conclude by \cite[Lemma 2.2]{Boivin}.
        \item Since $X\to\mathcal{X}$ is surjective, $|\mathcal{X}^{an}|$ is the quotient of $X(\mathbb{C})$ by the equivalence relation given by $R_X(\mathbb{C})$, which is the set of isomorphism classes of $\mathcal{X}(\mathbb{C})$. The automorphism group of $x$ in $\mathcal{X}^{an}$ is $\mathrm{pt}\times_{\mathcal{X}^{an}}\mathrm{pt}\simeq(\Spec\mathbb{C}\times_{\mathcal{X}}\Spec\mathbb{C})^{an}=G_x^{an}$ by (ii). Finally, if $x$ is a closed point of $|\mathcal{X}|$, let $\mathcal{U}\subset\mathcal{X}$ be the open substack with $|\mathcal{U}|=|\mathcal{X}|\setminus\{x\}$. By (iii), $\mathcal{U}^{an}$ is an open substack of $\mathcal{X}^{an}$, and its points are points of $\mathcal{X}^{an}$ different from $x$, hence $x$ is closed in $\mathcal{X}^{an}$.
    \end{enumerate}
\end{proof}

From now on, for a reductive group $G$, we will simply write $G$ for the complex reductive group $G^{an}$, and $[X^{an}/G]$ for $[X^{an}/G^{an}]$.

\subsection{From good moduli spaces to analytic good moduli spaces}

For a good moduli space, we have the following local structure theorem which is already mentioned in Remark \ref{rem:alper}.

\begin{theorem}[{\cite[Theorem 4.12]{AHR}}]\label{thm:locstrofgms}
    Let $\mathcal{X}$ be an algebraic stack. Assume that $\mathcal{X}$ admits a good moduli space $\pi\colon\mathcal{X}\to X$. Then for any closed point $x\in|\mathcal{X}|$, there is an \'etale neighborhood $W\to X$ of $\pi(x)$ with a cartesian diagram
    \[\begin{tikzcd}
        {[\Spec A/G_x]}\arrow[r]\arrow[d]\arrow[rd, phantom, "\square"]&\mathcal{X}\arrow[d, "\pi"]\\
        W=\Spec A^{G_x}\arrow[r]&X.
    \end{tikzcd}\]
\end{theorem}

From the point of view of the local structure of a good moduli space, to compare the good moduli space of $\mathcal{X}$ with the analytic good moduli space of $\mathcal{X}^{an}$, it is worth comparing GIT quotients with analytic Hilbert quotients first. 

\begin{lemma}\label{lem:anofGIT}
    Let $X=\Spec A$ be an affine $\mathbb{C}$-scheme of finite type with an action of $G$. Then the analytification of the affine GIT quotient $X\to\Spec A^G$ is the analytic Hilbert quotient of $X^{an}$.
\end{lemma}

\begin{proof}
    See \cite[Lemma~2.7]{Toda}; the case of a linear action on $\mathbb{C}^n$ is due to Luna \cite{Luna}.
\end{proof}

This extends easily to good moduli spaces, which is the easier direction of Theorem \ref{thmB}.

\begin{proposition}\label{prop:anofgms}
    Let $\pi\colon\mathcal{X}\to Y$ be a morphism from an algebraic stack to an algebraic space, which is a good moduli space. Then $\pi^{an}\colon\mathcal{X}^{an}\to Y^{an}$ is an analytic good moduli space.
\end{proposition}

\begin{proof}
    By Theorem \ref{thm:locstrofgms}, for any closed point $x\in|\mathcal{X}|$, there is an \'etale neighborhood $W=\Spec A^{G_x}$ of $\pi(x)$ with a cartesian diagram
    \[\begin{tikzcd}
        {[\Spec A/G_x]}\arrow[r]\arrow[d]\arrow[dr, phantom, "\square"]&\mathcal{X}\arrow[d, "\pi"]\\
        W=\Spec A^{G_x}\arrow[r, "g"']&Y.
    \end{tikzcd}\]
    Analytifying this diagram, by Proposition \ref{prop:anofalgstack}(ii) and (iv) we get a cartesian diagram with $[(\Spec A)^{an}/G_x]$ in the upper left corner; by Lemma \ref{lem:anofGIT}, and Proposition \ref{prop:hilbertproperties}(i), after replacing $W$ by a smaller open Stein neighborhood of $\pi(x)$ where $g^{an}$ is an open embedding, we see that $\pi^{an}\colon\mathcal{X}^{an}\to Y^{an}$ is an analytic good moduli space.
\end{proof}

\subsection{Complexification and orbit-convexity}

To show the other direction of Theorem \ref{thmB}, i.e. the converse of Proposition \ref{prop:anofgms}, we need to introduce the following notions from \cite{Heinzner91}. We fix a maximal compact subgroup $K$ of $G$ and denote its Lie algebra by $\mathfrak{k}$. In particular, we have $G=K^{\mathbb{C}}$. In \cite{Heinzner91}, all analytic spaces are assumed to be reduced, so we also assume it in this subsection. We start with the complexification of a $K$-action on an analytic space $X$.

\begin{definition}[\cite{Heinzner91}, \S 1.4]\label{def:complexifyofgpact}
    Let $K$ act on an analytic space $X$ holomorphically. A $G=K^{\mathbb{C}}$-space $X^{\mathbb{C}}$ together with a $K$-equivariant holomorphic map $\iota\colon X\to X^{\mathbb{C}}$ is called a \textbf{complexification of the $K$-space $X$} if for any $K$-equivariant holomorphic map $\varphi\colon X\to Y$ to a $G$-space $Y$, there is a unique $G$-equivariant holomorphic map $\varphi^{\mathbb{C}}\colon X^{\mathbb{C}}\to Y$ making the following diagram commute:
    \[\begin{tikzcd}
        X\arrow[rd, "\varphi"']\arrow[rr, "\iota"]&&X^{\mathbb{C}}\arrow[ld, "\varphi^{\mathbb{C}}"]\\
        &Y&
    \end{tikzcd}\]
\end{definition}

\begin{remark}\label{rem:complexify}
\begin{enumerate}[label=(\roman*)]
    \item By the universal property, a complexification of a $K$-space is unique up to a unique isomorphism.
    \item If $X$ is a $G$-space, then $(X,\,\id)$ is a complexification of $X$ (viewed as a $K$-space).
\end{enumerate}
\end{remark}

In general, a $K$-invariant subset $U$ of a $G$-space $X$ does not have $G\cdot U$ as its complexification. For example, consider $G=\mathbb{C}^*$, $K=S^1$ acting on $X=\mathbb{C}^*$ by multiplication. Any $K$-invariant subset of $X$ is a union of circles centered at the origin. Let $U=\{1<|z|<2\}\cup\{3<|z|<4\}$. The map $U\to\mathbb{C}^*$ given by $z\mapsto z$ on the first annulus and $z\mapsto 2z$ on the second annulus is $K$-equivariant and holomorphic, but it does not extend to a $G$-equivariant holomorphic map on $G\cdot U=\mathbb{C}^*$. Orbit-convexity is a sufficient condition for $G\cdot U$ to be the complexification of $U$:

\begin{definition}[\cite{Heinzner91}, \S 3]\label{def:orbconv}
    Let $X$ be a $G$-space. A $K$-invariant subset $U$ of $X$ is \textbf{orbit-convex} if for any $x\in U$, $\xi\in\mathfrak{k}$ with $\exp{i\xi}\cdot x\in U$, we have $\exp{it\xi}\cdot x\in U$ for $t\in[0,\,1]$.
\end{definition}

\begin{proposition}[\cite{Heinzner91} \S1.5, \S 3.3]\label{prop:complexifyoforbconv}
    Let $U$ be an orbit-convex $K$-invariant open subset of a $G$-space. Then $G\cdot U$ together with the inclusion $U\hookrightarrow G\cdot U$ is the complexification of $U$. That is, every $K$-equivariant holomorphic map from $U$ to a $G$-space $Y$ extends uniquely to a $G$-equivariant holomorphic map from $G\cdot U$ to $Y$.
\end{proposition}

The following is not stated in \cite{Heinzner91}, but it is a direct consequence of \cite[\S 6.3]{Heinzner91}.

\begin{proposition}\label{prop:locembtoCn}
    Let $S$ be a Stein $G$-space with the analytic Hilbert quotient $\pi_S\colon S\to S\quot G$, and let $Gs\subset S$ be a closed $G$-orbit. Then there are a saturated open neighborhood $U$ of $Gs$ in $S$, a $G$-representation $\mathbb{C}^n$ with analytic Hilbert quotient $\pi_n\colon\mathbb{C}^n\to\mathbb{C}^n\quot G$, and a $G$-equivariant biholomorphism of $U$ onto a closed analytic $G$-invariant subset $A$ of a saturated open subset $\Omega$ of $\mathbb{C}^n$.
\end{proposition}

\begin{proof}
    We apply the theorem on the existence of local complexification \cite[\S 6.3]{Heinzner91} to the Stein $K$-space $S$ and the point $\pi_S(s)$. It gives a $\pi_S$-saturated open subset $U\subset S$ containing $\pi_S^{-1}(\pi_S(s))$, a $K$-representation $\mathbb{C}^n$ (which extends to a $G$-representation $\mathbb{C}^n$), a closed analytic $G$-invariant subset $A$ of a $\pi_n$-saturated subset of $\mathbb{C}^n$, and a $K$-equivariant open embedding $\iota\colon U\to A$ such that $(A,\,\iota)$ is the complexification of $U$. Since $U$ is saturated, it is $G$-invariant, so $U$ itself is a $G$-space and $(U,\,\id)$ is also the complexification of $U$ (Remark \ref{rem:complexify}(ii)). By the uniqueness of complexification (Remark \ref{rem:complexify}(i)), $\iota$ is a $G$-equivariant biholomorphism of $U$ onto $A$.
\end{proof}

\begin{proposition}[\cite{Heinzner91} \S 5.3, \S 5.4]\label{prop:orbconvnbdCn}
    For a $G$-representation space $\mathbb{C}^n$ with the analytic Hilbert quotient $\pi_n\colon\mathbb{C}^n\to\mathbb{C}^n\quot G$, and a closed orbit $Gx\subset\mathbb{C}^n$, there is a point $x_0\in Gx$ such that every neighborhood of $Kx_0$ contains an orbit-convex $K$-invariant open neighborhood $V$ of $Kx_0$ for which $G\cdot V$ is $\pi_n$-saturated.
\end{proposition}

\begin{remark}\label{rem:Heinzner}
    In \cite{Heinzner91}, the point $x_0$ is a \textit{totally real point}, and such $V$ is called \textit{complete}. We will not use these notions, so we avoid introducing them here.
\end{remark}

\begin{lemma}\label{lem:orbconvnbd}
    Let $S$ be a Stein $G$-space with the analytic Hilbert quotient $\pi_S\colon S\to S\quot G$, and let $Gs\subset S$ be a closed $G$-orbit. Then there is a point $s_0\in Gs$ such that every neighborhood of $Ks_0$ in $S$ contains an orbit-convex $K$-invariant open neighborhood $V$ of $Ks_0$ for which $G\cdot V$ is a saturated open subset of $S$.
\end{lemma}

\begin{proof}
    Let $\iota\colon U\xrightarrow{\sim}A\subset\Omega\subset\mathbb{C}^n$ be as in Proposition \ref{prop:locembtoCn}. Since $U$ is a saturated open subset, $\pi_S|_U\colon U\to\pi_S(U)$ is an analytic Hilbert quotient (Proposition \ref{prop:hilbertproperties}(i)), so the $G$-invariant map $\pi_n\circ\iota$ factors as
    \begin{equation}\label{eq:factorpin}
        \pi_n\circ\iota=h\circ\pi_S|_U,\qquad h\colon\pi_S(U)\to\mathbb{C}^n\quot G,
    \end{equation}
    by Proposition \ref{prop:hilbertproperties}(iv).

    The orbit $\iota(Gs)$ is closed in $A$, hence in $\Omega$. Moreover it is contained in the fiber $\pi_n^{-1}(\pi_n(\iota(s)))$, which is closed in $\mathbb{C}^n$ and contained in $\Omega$ because $\Omega$ is $\pi_n$-saturated. Therefore $\iota(Gs)$ is a closed orbit in $\mathbb{C}^n$. Let $x_0\in\iota(Gs)$ be the point given by Proposition \ref{prop:orbconvnbdCn} and put $s_0=\iota^{-1}(x_0)$.

    Let $O$ be a neighborhood of $Ks_0$ in $S$. Choose an open subset $O'\subset\Omega$ containing $Kx_0$ with $O'\cap A\subset\iota(O\cap U)$, and choose by Proposition \ref{prop:orbconvnbdCn} an orbit-convex $K$-invariant open neighborhood $V'\subset O'$ of $Kx_0$ such that $G\cdot V'$ is $\pi_n$-saturated. Put $V\coloneqq\iota^{-1}(V'\cap A)$. Then $V$ is a $K$-invariant open neighborhood of $Ks_0$ contained in $O$. It is orbit-convex in $U$, being the preimage of an orbit-convex subset under a $G$-equivariant map, and hence orbit-convex in $S$ because $U$ is $G$-invariant. Finally, since $A$ is $G$-invariant and $G\cdot V'$ is $\pi_n$-saturated, \eqref{eq:factorpin} gives
    \[G\cdot V=\iota^{-1}(G\cdot V'\cap A)=(\pi_n\circ\iota)^{-1}\left(\pi_n(G\cdot V')\right)=\pi_S^{-1}\left(h^{-1}(\pi_n(G\cdot V'))\right),\]
    and $\pi_n(G\cdot V')$ is open. Hence $G\cdot V$ is a saturated open subset of $S$.
\end{proof}

\subsection{Analytic Luna's fundamental lemma}\label{subsec:AnLunafundlem}

The following theorem is an analytic version of Luna's fundamental lemma which is a variant of Heinzner's theorem \cite[\S2 Proposition 2]{Heinzner88} (see also \cite[Lemma 8.5]{Greb10}), allowing nonreduced spaces. Our proof follows a strategy similar to that of Heinzner and Schwarz \cite[Lemma 14.3]{HS}.

\begin{theorem}\label{thm:AnLunafundlem}
    Let $p_X\colon X\to X\quot G$, $p_Y\colon Y\to Y\quot G$ be analytic Hilbert quotients, and let $f\colon X\to Y$ be a $G$-equivariant \'etale holomorphic map. By universality, we have the commutative diagram 
    \[\begin{tikzcd}
        X\arrow[r, "f"]\arrow[d, "p_X"']&Y\arrow[d, "p_Y"]\\
        X\quot G\arrow[r, "g"']&Y\quot G.
    \end{tikzcd}\]
    Let $x\in X$, and $y=f(x)$. If
    \begin{enumerate}[label=(\roman*)]
        \item $Gy\subset Y$ is a closed $G$-orbit;
        \item $f|_{Gx}$ is injective,
    \end{enumerate}
    then $Gx\subset X$ is also a closed $G$-orbit and there are open neighborhoods $N,\,W$ of $p_X(x),\,p_Y(y)$ respectively such that
    \[f|_{p_X^{-1}(N)}\colon p_X^{-1}(N)\xrightarrow{\sim}p_Y^{-1}(W),\quad g|_{N}\colon N\xrightarrow{\sim}W\]
    are biholomorphic. In particular, $g$ is \'etale at $p_X(x)$ and $p_X^{-1}(N)\simeq N\times_W p_Y^{-1}(W)$.
\end{theorem}

\begin{proof}\noindent
    \begin{enumerate}[label=\textit{Step }\arabic*.]
        \item \textit{Reduction}:\\
        We may replace $Y\quot G$ by a Stein open neighborhood $U$ of $p_Y(y)$, and replace $Y$, $X$, $X\quot G$ by the preimages of this neighborhood. Therefore, we may assume that $Y$ and $Y\quot G$ are both Stein by Proposition \ref{prop:hilbertproperties}(i), (vi).

        A bijective \'etale holomorphic map is biholomorphic. Hence it suffices to find open neighborhoods $N$, $W$ such that $f$ maps $p_X^{-1}(N)$ bijectively onto $p_Y^{-1}(W)$ and to show $Gx$ is closed: then $f|_{p_X^{-1}(N)}$ is a $G$-equivariant biholomorphism, and since $p_X^{-1}(N)\to N$ and $p_Y^{-1}(W)\to W$ are categorical quotients (Proposition \ref{prop:hilbertproperties}(i), (iv)), the induced map $g|_N\colon N\to W$ is biholomorphic as well. These remaining assertions only concern the underlying topological spaces. We may therefore replace $X$ and $Y$ by their reductions to assume they are reduced (cf. \cite{HH}).

        Finally, since $f|_{Gx}$ is injective and the statement only depends on the orbit, we may replace $(x,\,y)$ by $(\alpha x,\,\alpha y)$ for any $\alpha\in G$. Hence we may assume that $y$ is the special point of the closed orbit $Gy\subset Y$ given by Lemma \ref{lem:orbconvnbd}.
        \item \textit{A local inverse near $Kx$}:\\
        The map $f$ is injective on the compact set $Kx$ and is a local homeomorphism. Hence $f$ is injective on some open neighborhood of $Kx$: otherwise there are sequences $a_n\neq b_n$ with $f(a_n)=f(b_n)$ which, after passing to subsequences, converge to points $a,\,b\in Kx$; then $f(a)=f(b)$, so $a=b$, contradicting the injectivity of $f$ near $a$. As $K$ is compact, we may shrink this neighborhood to a $K$-invariant open neighborhood $U_0$ of $Kx$. Then $f(U_0)$ is a $K$-invariant open neighborhood of $Ky$ and
        \[\sigma\coloneqq(f|_{U_0})^{-1}\colon f(U_0)\to U_0\]
        is a $K$-equivariant biholomorphic map.
        \item \textit{Extension to a saturated neighborhood of $Gy$}:\\
        By Lemma \ref{lem:orbconvnbd}, there is an orbit-convex $K$-invariant open subset $V$ with $Ky\subset V\subset f(U_0)$ such that $Y_1\coloneqq G\cdot V$ is saturated. Put
        \[Y_1=p_Y^{-1}(W),\qquad W\coloneqq p_Y(Y_1),\]
        and $W$ is an open neighborhood of $p_Y(y)$. By Proposition \ref{prop:complexifyoforbconv}, $\sigma|_{V}$ extends uniquely to a $G$-equivariant holomorphic map $\widetilde{\sigma}\colon Y_1\to X$. Both $f\circ\widetilde{\sigma}$ and the inclusion $Y_1\hookrightarrow Y$ are $G$-equivariant extensions of the inclusion $V\hookrightarrow Y$, so by the uniqueness in Proposition \ref{prop:complexifyoforbconv}, $f\circ\widetilde{\sigma}=\id_{Y_1}$. Note that $\widetilde{\sigma}(y)=\sigma(y)=x$, hence $\widetilde{\sigma}(Gy)=Gx$.
        \item \textit{The sheet through $Gx$}:\\
        Put
        \[X_1\coloneqq f^{-1}(Y_1)=p_X^{-1}(g^{-1}(W)),\qquad X_1'\coloneqq\widetilde{\sigma}(Y_1)\subset X_1.\]
        Since $\widetilde{\sigma}$ is a section of the \'etale map $f|_{X_1}\colon X_1\to Y_1$, it is an open embedding, so $X_1'$ is a $G$-invariant open subset of $X_1$. On the other hand,
        \[X_1'=\{z\in X_1\mid\widetilde{\sigma}(f(z))=z\}\]
        is closed in $X_1$. Moreover $f$ maps $X_1'$ bijectively onto $Y_1$, with inverse $\widetilde{\sigma}$. Note that $\widetilde{\sigma}\circ f=\id$ holds on $X_1'$ only, and $f$ need not be injective on $X_1$.
        \item \textit{$X_1'$ is saturated}:\\
        Since $X_1'$ is open and closed in $X_1$, the function $e$ which is $1$ on $X_1'$ and $0$ on $X_1\setminus X_1'$ is a $G$-invariant function on $X_1=p_X^{-1}(g^{-1}(W))$. By Definition \ref{def:hilbertquotient} (ii), $e=\overline{e}\circ p_X$ for a holomorphic function $\overline{e}$ on $g^{-1}(W)$. Put 
        \[N\coloneqq\{v\in g^{-1}(W)\mid \overline{e}(v)\neq 0\}.\]
        Then $N$ is open in $X\quot G$, $p_X^{-1}(N)=X_1'$, and $p_X(x)\in N$ since $x\in X_1'$.
        \item \textit{$Gx$ is closed and conclusion}:\\
        By \textit{Step 4} and \textit{Step 5}, $f$ maps $X_1'=p_X^{-1}(N)$ bijectively onto $Y_1=p_Y^{-1}(W)$. It remains to show that $Gx$ is closed in $X$. Since $f|_{X_1'}\colon X_1'\to Y_1$ is a homeomorphism and $Gy$ is closed in $Y_1$, the orbit $Gx=\widetilde{\sigma}(Gy)$ is closed in $X_1'$. Since $Gx$ is contained in the fiber $p_X^{-1}(p_X(x))\subset p_X^{-1}(N)=X_1'$ which is closed in $X$, the orbit $Gx$ is also closed in $X$.
    \end{enumerate}
\end{proof}

\subsection{Proof of Theorem \ref{thmB}}

\begin{lemma}\label{lem:closedpts}
    Let $\pi\colon\mathcal{X}\to Y$ be a morphism from an algebraic stack to an algebraic space such that $\pi^{an}$ is an analytic good moduli space. Let $x\in|\mathcal{X}|$ be a closed point, and let $(U,S,H)$ be a local quotient chart of $\pi^{an}$ with $\pi^{an}(x)\in U$. Let $s\in S$ be a point lying over $x$ under $S\to[S/H]\simeq(\pi^{an})^{-1}(U)$. Then
    \begin{enumerate}[label=(\roman*)]
        \item $Hs$ is a closed $H$-orbit in $S$, and the stabilizer $H_s\simeq G_x^{an}$;
        \item $G_x$ is reductive.
    \end{enumerate}
\end{lemma}

\begin{proof}
    \begin{enumerate}[label=(\roman*)]
        \item By Proposition \ref{prop:anofalgstack}(v), $x$ is a closed point in $|\mathcal{X}^{an}|$, hence of the open substack $(\pi^{an})^{-1}(U)\simeq [S/H]$. By Proposition \ref{prop:quotientstack}(iv), $Hs$ is a closed orbit in $S$. By Proposition \ref{prop:anofalgstack}(v) again, the automorphism group of $x$ in $\mathcal{X}^{an}$ is $G_x^{an}$, so $H_s\simeq G_x^{an}$.
        \item The orbit $Hs\simeq H/H_s$ is a closed analytic subspace of the Stein space $S$, hence Stein. By Matsushima's theorem (\cite{Matsushima}), $H_s\simeq G_x^{an}$ is reductive, hence $G_x$ is reductive.
    \end{enumerate}
\end{proof}

\begin{theorem}\label{thm:gmsiffagms}
    Let $\pi\colon\mathcal{X}\to Y$ be a morphism from an algebraic stack of finite type over $\mathbb{C}$ with affine diagonal to a separated algebraic space and $\pi^{an}\colon\mathcal{X}^{an}\to Y^{an}$ be its analytification. Then $\pi$ is a good moduli space if and only if $\pi^{an}$ is an analytic good moduli space.
\end{theorem}

\begin{proof}
    ($\Rightarrow$) is Proposition \ref{prop:anofgms}.\\
    ($\Leftarrow$) Let $x\in|\mathcal{X}|$ be a closed point. By Lemma \ref{lem:closedpts}, $G\coloneqq G_x$ is reductive. Hence by \cite[Theorem 1.1]{AHR} there is an affine scheme $\Spec A$ of finite type with an action of $G$, a closed point $w\in\Spec A$ fixed by $G$, and an affine \'etale map $f\colon ([\Spec A/G],\,w)\to(\mathcal{X},\,x)$ inducing an isomorphism of stabilizer groups at $w$. Let $q\colon\Spec A\to\Spec A^G$ be the affine GIT quotient and put $v\coloneqq q(w)$. Since $[\Spec A/G]\to\Spec A^G$ is a good moduli space, by universality of good moduli spaces (\cite[Theorem 6.6]{Alper}) the morphism $\pi\circ f$ induces a morphism $g\colon\Spec A^{G}\to Y$ with a commutative diagram
    \begin{equation}\label{eq:figofgms}
    \begin{tikzcd}
        {[\Spec A/G]}\arrow[rrd, bend left, "f"]\arrow[rdd, bend right]\arrow[rd, dashed, "h"]&&\\
        &\Spec A^G\times_Y\mathcal{X}\arrow[r]\arrow[d]\arrow[rd, phantom, "\square"]&\mathcal{X}\arrow[d, "\pi"]\\
        &\Spec A^G\arrow[r, "g"']&Y
    \end{tikzcd}
    \end{equation}
    The goal is to find a Zariski open neighborhood $V$ of $v$ in $\Spec A^G$ such that $h$ is an isomorphism over $V$. The assertion would follow from this since being a good moduli space is \'etale local on $Y$ (\cite{Alper}) and these \'etale charts cover $Y$ (since for any $y\in Y(\mathbb{C})$, the surjectivity of $\pi^{an}$ implies that $\pi^{-1}(y)$ is a nonempty closed substack, so there is a closed point $x\in|\mathcal{X}|$ such that $\pi(x)=y$).
    \begin{enumerate}[label=\textit{Step \arabic*.}]
        \item \textit{$g$ is \'etale at $v$ and $h^{an}$ is an isomorphism over a Euclidean open neighborhood $N$ of v}:\\
        It suffices to show that $g^{an}$ is \'etale at $v$. We analytify the outer square of (\ref{eq:figofgms}), and we may replace $\pi^{an}$ by a local quotient chart $(U,S,H)$ with the analytic Hilbert quotient $p_S\colon S\to U$ (since the problem is local on the target) and replace $(\Spec A^G)^{an}$, $[(\Spec A)^{an}/G]$ by its preimages. We get 
        \begin{equation}\label{eq:figoflocagms}
        \begin{tikzcd}
            P\arrow[r, "\psi"]\arrow[d]\arrow[rd, phantom, "\square"]&S\arrow[d]\\
            {[(g^{an}\circ q^{an})^{-1}(U)/G]}\arrow[r, "f^{an}"']\arrow[d]&{[S/H]}\arrow[d, "\pi^{an}"]\\
            (g^{an})^{-1}(U)\arrow[r, "g^{an}"']&U
        \end{tikzcd}
        \end{equation}
        where $P=[(g^{an}\circ q^{an})^{-1}(U)/G]\times_{[S/H]}S$. Since $f$ is affine \'etale, $f^{an}$ is representable and \'etale by Proposition \ref{prop:anofalgstack} (iii); hence $P$ is an analytic space and $\psi$ is \'etale. Since $S\to[S/H]$ is a principal $H$-bundle (Proposition \ref{prop:quotientstack} (i)), so is $P\to [(g^{an}\circ q^{an})^{-1}(U)/G]$. Therefore, $[(g^{an}\circ q^{an})^{-1}(U)/G]\simeq[P/H]$, and $\psi$ is $H$-equivariant. Since $[P/H]\to (g^{an})^{-1}(U)$ is an analytic good moduli space (Proposition \ref{prop:anofgms}), the composite $p_P\colon P\to[P/H]\to (g^{an})^{-1}(U)$ is an analytic Hilbert quotient by Theorem \ref{thm:agmsiffhilbert}. 

        We now check the assumptions of Theorem \ref{thm:AnLunafundlem} for $\psi$. Choose a point $\widetilde{w}\in P$ lying over $w\in [(g^{an}\circ q^{an})^{-1}(U)/G]$ and put $s\coloneqq \psi(\widetilde{w})$ lying over $x$.
        \begin{enumerate}[label=(\roman*)]
            \item The orbit $Hs$ is closed in $S$ by Lemma \ref{lem:closedpts} (i).
            \item The stabilizer $H_{\widetilde{w}}$ is the stabilizer of the point $w$ of $[P/H]\simeq[(g^{an}\circ q^{an})^{-1}(U)/G]$, and $H_s$ is the stabilizer of the point $x$ of $[S/H]$. By Proposition \ref{prop:anofalgstack}(v), the map $H_{\widetilde{w}}\to H_s$ is the analytification of the isomorphism $G_w\to G_x$ induced by $f$, hence $H_{\widetilde{w}}=H_s$, and $\psi$ maps $H\widetilde{w}\simeq H/H_{\widetilde{w}}$ bijectively onto $Hs\simeq H/H_s$.
        \end{enumerate}
        Applying Theorem \ref{thm:AnLunafundlem} to the outer square of (\ref{eq:figoflocagms}), we find open neighborhoods $N\subset (g^{an})^{-1}(U)\subset (\Spec A^G)^{an}$ of $v=p_P(\widetilde{w})$ and $W\subset U$ of $\pi^{an}(x)$ such that 
        \[\psi\colon p_P^{-1}(N)\xrightarrow{\sim}p_S^{-1}(W),\quad g^{an}\colon N\xrightarrow{\sim}W\]
        are biholomorphic. Moreover, by Proposition \ref{prop:anofalgstack}(ii) and Proposition \ref{prop:quotientstack}(iii), over $N$, the morphism $h^{an}$ is the morphism 
        \[[p_P^{-1}(N)/H]\to N\times_W[p_S^{-1}(W)/H]\]
        induced by $\psi$ and $g^{an}$, which is an isomorphism.
        \item  \textit{Let $V'$ be the \'etale locus of $g$, which is Zariski open in $\Spec A^G$. Then $h$ is affine, \'etale over $V'$}:\\
        Since $f$ is affine and $\Spec A^G\times_Y\mathcal{X}\to\mathcal{X}$ is affine (being a base change of $g$, which is affine because $Y$ is separated), $h$ is affine, and so is its restriction over $V'$. Over $V'$, both $[q^{-1}(V')/G]\to\mathcal{X}$ and $V'\times_Y\mathcal{X}\to\mathcal{X}$ are \'etale, hence so is $h$.
        \item \textit{There is a Zariski open neighborhood $V$ of $v$ such that $h|_V\colon[q^{-1}(V)/G]\to V\times_Y\mathcal{X}$ is an isomorphism}:\\
        Write $\mathcal{U}=[q^{-1}(V')/G]$, and $\mathcal{T}=V'\times_Y\mathcal{X}$. Let $T\to\mathcal{T}$ be a smooth presentation of $\mathcal{T}$, then $U\coloneqq \mathcal{U}\times_{\mathcal{T}}T$ is a smooth presentation of $\mathcal{U}$. From \textit{Step 2}, we know that $h$ is affine, \'etale over $V'$. Whether $h$ is an isomorphism can be checked on $h_T\colon U\to T$.
        \[\begin{tikzcd}
            U\arrow[r, "h_T"]\arrow[d]\arrow[rd, phantom, "\square"]&T\arrow[d]&\\
            \mathcal{U}\arrow[r, "h"']&\mathcal{T}\arrow[r]&V'
        \end{tikzcd}\]
         An \'etale morphism is an isomorphism if and only if it is a monomorphism and surjective. We measure the failure of both:
        \begin{itemize}
            \item $D_1\coloneqq T\setminus h_T\left(U\right)$, the non-surjective locus. It is closed in $T$ since $h_T$ is \'etale.
            \item $D_2\coloneqq\im\left(U\times_T U\setminus\Delta_{h_T}(U)\to T\right)$. Since $h_T$ is \'etale and separated, the diagonal $\Delta_{h_T}$ is an open and closed embedding, so $U\times_T U\setminus\Delta_{h_T}(U)$ is open and $D_2$ is open in $T$. Over an open subset of $T$ missing $D_2$, the diagonal $\Delta_{h_T}$ is an isomorphism, i.e. $h_T$ is a monomorphism.
            \item $B\coloneqq\im\left(D_1\cup D_2\subset T\to V'\right)$. By Chevalley's theorem, $B$ is a constructible subset of $V'$.
        \end{itemize}
        
        By construction, $h$ is an isomorphism over every open subset of $V'$ which does not meet $B$. By \textit{Step 1}, $h^{an}$ is an isomorphism over $N\cap(V')^{an}$, so $h_T$ is bijective on $\mathbb{C}$-points lying over $N\cap(V')^{an}$. Hence no $\mathbb{C}$-point of $D_1\cup D_2$ lies over $N$, i.e.\ $B\cap N=\emptyset$. Since $B$ is constructible, the set of $\mathbb{C}$-points of its Zariski closure $\overline{B}$ is the closure of $B(\mathbb{C})$ in the Euclidean topology by Proposition \ref{prop:fanprop}(iii). As $N$ is a Euclidean open neighborhood of $v$ disjoint from $B$, we get $v\notin\overline{B}$. Therefore $V\coloneqq V'\setminus\overline{B}$ is a Zariski open neighborhood of $v$ over which $h$ is an isomorphism. This finishes the proof.
    \end{enumerate}
\end{proof}

\begin{corollary}\label{cor:affGITiffHilb}
    Let $G$ be a reductive group acting on a separated scheme $X$ of finite type over $\mathbb{C}$, and let $\phi\colon X\to Y$ be a $G$-invariant morphism to a separated algebraic space of finite type. Then the following are equivalent:
    \begin{enumerate}[label=(\roman*)]
        \item $\phi\colon X\to Y$ is a good quotient; that is, $\phi$ is affine and $\mathcal{O}_Y\simeq(\phi_*\mathcal{O}_X)^G$.
        \item $\pi\colon [X/G]\to Y$ is a good moduli space;
        \item $\pi^{an}\colon [X^{an}/G]\to Y^{an}$ is an analytic good moduli space;
        \item $\phi^{an}\colon X^{an}\to Y^{an}$ is an analytic Hilbert quotient.
    \end{enumerate}
\end{corollary}

\begin{proof}
    (i)$\Rightarrow$(ii) \'Etale locally $\pi$ is a good moduli space by \cite[Theorem 13.2]{Alper}, and being a good moduli space is \'etale local on the target.\\ (ii)$\Rightarrow$(i): Since $X\to [X/G]$ is affine and $\pi$ is cohomologically affine, $\phi$ is cohomologically affine, hence affine by \cite[Proposition 3.3]{Alper}.\\
    (ii)$\Leftrightarrow$(iii) by Theorem \ref{thm:gmsiffagms}.\\
    (iii)$\Leftrightarrow$(iv) by Theorem \ref{thm:agmsiffhilbert}.
\end{proof}

\begin{remark}\label{rem:GITiffHilb}
    The implication (iv)$\Rightarrow$(i) in Corollary \ref{cor:affGITiffHilb} is closely related to the result of Greb \cite[Theorem 1.1]{Greb15}. Let $G$ be a complex reductive group and let $X$ be a $G$-irreducible normal algebraic $G$-variety, where $G$-irreducibility means that $G$ acts transitively on the set of irreducible components of $X$. Greb proved that if a $G$-invariant analytically Zariski-open subset $U\subset X^{an}$ admits an analytic Hilbert quotient $\pi\colon U\to Q$ with $Q$ compact, then $U$ is algebraically Zariski-open, $Q$ admits the structure of an algebraic space (cf. \cite{Artin}), and $\pi$ is induced by a good quotient.

    A key step of its proof is to establish the affineness of the quotient morphism once its algebraicity has been established \cite[Theorem 3.10]{Greb15}. Corollary \ref{cor:affGITiffHilb} shows that, provided the morphism is algebraic to begin with, the same conclusion holds without any normality or $G$-irreducibility assumption on the source or any \emph{properness} assumption on the target. In fact, the source need not even be reduced.
\end{remark}


\begin{thebibliography}{99}

\bibitem{Alper}
J. Alper, \textit{Good moduli spaces for Artin stacks},
Ann. Inst. Fourier (Grenoble) \textbf{63} (2013), no.~6, 2349--2402.

\bibitem{AHR}
J. Alper, J. Hall, D. Rydh, \textit{A Luna \'etale slice theorem for algebraic stacks},
Ann. of Math. (2) \textbf{191} (2020), no.~3, 675--738.

\bibitem{Artin}
M. Artin, \textit{Algebraization of formal moduli. II. Existence of modifications}, Ann. of Math. (2) \textbf{91} (1970), 88--135.

\bibitem{Benoist}
O. Benoist, \textit{Stein spaces and Stein algebras}, Bull. Pol. Acad. Sci. Math. \textbf{73} (2025), 183--190.

\bibitem{Boivin}
A. Boivin, \textit{Notes on complex analytic stacks}, 2023, ⟨hal-04148188⟩, preprint.

\bibitem{Cartan}
H. Cartan, \textit{Id\'eaux et modules de fonctions analytiques de variables complexes},
Bull. Soc. Math. France \textbf{78} (1950), 29--64.

\bibitem{DM}
P. Deligne, D. Mumford, \textit{The irreducibility of the space of curves of given genus}, Inst. Hautes \'Etudes Sci. Publ. Math. \textbf{36} (1969), 75--109.

\bibitem{Forster}
O. Forster, \textit{Zur Theorie der Steinschen Algebren und Moduln}, Math. Z. \textbf{97} (1967), 376–405.

\bibitem{GR}
H. Grauert, R. Remmert, \textit{Theory of Stein Spaces},
Grundlehren der Mathematischen Wissenschaften \textbf{236}, Springer-Verlag, Berlin, 1979.

\bibitem{Greb15}
D. Greb, \textit{Complex-analytic quotients of algebraic $G$-varieties}, Math. Ann. \textbf{363} (2015), no.~1--2, 77--100.

\bibitem{Greb10}
D. Greb, \textit{Projectivity of analytic Hilbert and Kähler quotients}, Trans. Amer. Math. Soc. \textbf{362} (2010), 3243--3271.

\bibitem{SGA1}
A. Grothendieck (ed.), \textit{Rev\^etements \'etales et groupe fondamental (SGA 1)},
S\'eminaire de G\'eom\'etrie Alg\'ebrique du Bois Marie 1960--61,
Lecture Notes in Mathematics \textbf{224}, Springer-Verlag, Berlin, 1971.

\bibitem{HH}
J. Hausen, P. Heinzner, \textit{Actions of compact groups on coherent sheaves},
Transform. Groups \textbf{4} (1999), no.~1, 25--34.

\bibitem{HS}
P. Heinzner, G. W. Schwarz, \textit{Cartan decomposition of the moment map}, Math. Ann. \textbf{337} (2007), no. 1, 197--232.

\bibitem{Heinzner91}
P. Heinzner, \textit{Geometric invariant theory on Stein spaces},
Math. Ann. \textbf{289} (1991), no.~4, 631--662.

\bibitem{Heinzner88}
P. Heinzner, \textit{Linear \"aquivariante Einbettungen Steinscher R\"aume}, Math. Ann. \textbf{280} (1988), no. 1, 147--160.

\bibitem{HMP}
P. Heinzner, L. Migliorini, M. Polito, \textit{Semistable quotients},
Ann. Scuola Norm. Sup. Pisa Cl. Sci. (4) \textbf{26} (1998), no.~2, 233--248.

\bibitem{Kaup}
L. Kaup, \textit{Eine Künnethformel für Fréchetgarben}, Math. Z. \textbf{97} (1967), 158–168.

\bibitem{KM}
S. Keel, S. Mori, \textit{Quotients by groupoids}, Ann. of Math. (2) \textbf{145} (1997), no.~1, 193--213.

\bibitem{Luna}
D. Luna, \textit{Fonctions diff\'erentiables invariantes sous l'op\'eration d'un groupe r\'eductif},
Ann. Inst. Fourier (Grenoble) \textbf{26} (1976), no.~1, 33--49.

\bibitem{LunaSlice}
D. Luna, \textit{Slices \'etales},
in: Sur les groupes alg\'ebriques, Bull. Soc. Math. France, M\'em. \textbf{33},
Soc. Math. France, Paris, 1973, 81--105.

\bibitem{Matsushima}
Y. Matsushima, \textit{Espaces homogènes de Stein des groupes de Lie complexes}, Nagoya Math. J. \textbf{16} (1960), 205--218.

\bibitem{GIT}
D. Mumford, J. Fogarty, F. Kirwan, \textit{Geometric Invariant Theory}, 3rd ed.,
Ergebnisse der Mathematik und ihrer Grenzgebiete (2) \textbf{34},
Springer-Verlag, Berlin, 1994.

\bibitem{Roberts}
M. Roberts, \textit{A note on coherent $G$-sheaves},
Math. Ann. \textbf{275} (1986), no.~4, 573--582.

\bibitem{Snow}
D. M. Snow, \textit{Reductive group actions on Stein spaces},
Math. Ann. \textbf{259} (1982), no.~1, 79--97.

\bibitem{Toda}
Y. Toda, \textit{Moduli stacks of semistable sheaves and representations of Ext-quivers},
Geom. Topol. \textbf{22} (2018), no.~5, 3083--3144.

\bibitem{Treves}
F. Tr\`eves, \textit{Topological Vector Spaces, Distributions and Kernels},
Academic Press, New York, 1967.

\end{thebibliography}
\end{document}